\documentclass[preprint,12pt]{elsarticle_delete_preprint}
\usepackage{amsfonts}

\usepackage{xcolor}
\usepackage{tikz}
\usepackage{tikz-cd}
\usepackage{bbm}
\usepackage{caption}

\usepackage{booktabs}
\usepackage{enumitem}
\usepackage{microtype}
\usepackage[colorlinks=true,linkcolor=blue,citecolor=blue,urlcolor=blue]{hyperref}

\usepackage{graphics}
\usepackage{amssymb}
\usepackage{amsthm}
\usepackage{amsfonts}
\usepackage{mathrsfs}
\usepackage{amscd,amssymb,amsmath,graphicx,verbatim,xy,bm,cases}
\usepackage[TS1,OT1,T1]{fontenc}
\newtheorem{theorem}{Theorem}[section]
\newtheorem{lemma}[theorem]{Lemma}
\newtheorem{corollary}[theorem]{Corollary}
\newtheorem{proposition}[theorem]{Proposition}

\theoremstyle{definition}
\newtheorem{definition}[theorem]{Definition}
\newtheorem{example}[theorem]{Example}

\theoremstyle{remark}
\newtheorem{remark}[theorem]{Remark}

\catcode`@=11
\let\@int\int \def\int{\displaystyle\@int}
\let\@lim\lim \def\lim{\displaystyle\@lim}
\let\@sum\sum \def\sum{\displaystyle\@sum}
\let\@sup\sup \def\sup{\displaystyle\@sup}
\let\@inf\inf \def\inf{\displaystyle\@inf}
\let\@cap\cap \def\cap{\displaystyle\@cap}
\let\@cup\cup \def\cup{\displaystyle\@cup}
\let\@max\max \def\max{\displaystyle\@max}
\let\@min\min \def\min{\displaystyle\@min}
\let\@frac\frac \def\frac{\displaystyle\@frac}
\let\@iint\iint \def\iint{\displaystyle\@iint}

\def\epsilon{\varepsilon}

\def\B{\bm{B}}
\def\x{\bm{x}}

\def\I{\bm{I}}

\newcommand{\Hc}{\mathbb H_{\mathrm c}}
\newcommand{\GL}{\operatorname{GL}}
\newcommand{\U}{\operatorname{U}}
\newcommand{\diag}{\operatorname{diag}}
\newcommand{\tr}{\operatorname{tr}}
\newcommand{\etaop}{\eta}
\newcommand{\iu}{\mathrm{i}}
\newcommand{\ju}{\mathrm{j}}
\newcommand{\ku}{\mathrm{k}}

\numberwithin{equation}{section}
\begin{document}

\begin{frontmatter}
\title{Unitary Similarity and Reduction to Complex Form
	for Commutative Quaternion Matrices}

\author[a]{Cailing Yao}
\ead{yaocl@ccucm.edu.cn}

\author[b]{Jiaxing He}
\ead{2026800065@cust.edu.cn}

\author[a]{Xiying Han\corref{*}}
\cortext[*]{Corresponding author.}\ead{hanxy@ccucm.edu.cn}

\address[a]{School of Medical Informatics, Changchun University of Chinese Medicine, Changchun 130117, China}

\address[b]{School of Mathematics and Statistics, Changchun University of Science and Technology, Changchun 130022, China}

\begin{abstract}
  We study unitary similarity of commutative quaternion
  matrices under the three principal conjugations, with particular
  emphasis on reduction to the naturally embedded complex matrix
  algebra. The idempotent decomposition yields independent unitary
  actions for the first conjugation and coupled similarity actions
  for the other two. For the second and third conjugations,
  reduction is equivalent to the existence of a nonsingular complex
  symmetric intertwining matrix and a Hermitian positive definite
  intertwining matrix, respectively. For scalar shifts of rank-one
  square-zero components in arbitrary dimension, we obtain explicit
  necessary and sufficient conditions: two vector independence
  conditions with one exceptional case for the second conjugation,
  and a scalar positivity condition for the third. In this class,
  we parametrize all admissible intertwining matrices and reducing
  transformations and determine the resulting complex matrices up
  to unitary similarity for the third conjugation. We also give
  reduction criteria for diagonal component pairs and a spectral
  parametrization when one component has simple spectrum. Finally,
  we characterize structure-preserving transformations of the
  complex representation, determine the unitary normalizer of
  the represented algebra, and describe joint spectral invariants
  and stabilizer groups for simultaneously diagonalizable families.
\end{abstract}
\end{frontmatter}
\tableofcontents
\section{Introduction}

Hamilton introduced quaternions in 1843 as a four-dimensional
noncommutative extension of the real numbers~\cite{Zhang1997}. Their matrix theory includes spectral decompositions
and complex representations.
For a survey, see Zhang~\cite{Zhang1997}.
Quaternion methods also provide tools for signal and color
image processing~\cite{EllLeBihanSangwine2014}.
The commutative quaternion algebra considered here
has historical antecedents in Cockle's tessarines
and Segre's bicomplex numbers.
This historical development is discussed by
Cerroni~\cite{Cerroni2017}.
In the reduced biquaternion formulation, the algebra has
been used to develop Fourier transforms for signal and
image processing~\cite{PeiChangDing2004}.
Eigenvalue and singular value decompositions of
commutative quaternion matrices have also been developed,
with applications to color image approximation~\cite{PeiChangDingChen2008}.

For Hamilton quaternion matrices, Wiegmann~\cite{Wiegmann1961} established
the equivalence between quaternionic unitary similarity and
complex unitary similarity of the associated complex adjoint
matrices. In a related preprint, Yao, Hou, and
Feng~\cite{YaoHouFeng2026} study unitary similarity of dual
complex and dual quaternion matrices. They prove the analogous
equivalence for dual quaternion matrices and their dual complex
adjoint matrices, and extend it to finite families.

The commutative quaternion algebra considered here has a
different structure. It is a commutative algebra with zero
divisors, isomorphic to $\mathbb C\oplus\mathbb C$. It is
historically related to Segre's bicomplex numbers
\cite{Cerroni2017} and is also known as the reduced
biquaternion algebra in signal and image processing
\cite{PeiChangDing2004}.
Its standard complex
representation has two labeled idempotent components.
We use the following numbering convention for the
three principal conjugations. Write
$A=A_+e_++A_-e_-$, where $A_+,A_-\in M_n(\mathbb C)$
and $e_\pm=(1\pm\ju)/2$, where $\ju^2=1$ and $\ju$ commutes with $\mathbb C$.
The three principal conjugations induce the matrix adjoints
\[
A^{\dagger_1}=A_+^He_++A_-^He_-,\qquad
A^{\dagger_2}=A_-^Te_++A_+^Te_-,\qquad
A^{\dagger_3}=A_-^He_++A_+^He_-.
\]
Here $T$ and $H$ denote transpose and conjugate transpose,
respectively. The associated unitary similarities act
independently on the two components for the first
conjugation and couple them for the second and third.
These different component actions require a
conjugation-dependent formulation of unitary similarity.
We therefore ask which transformations of the complex
representation correspond to unitary similarities over
the original algebra.

The commutative quaternion algebra, its principal
conjugations, and related equivalence relations for
matrices over this algebra have been studied
in~\cite{KosalTosun2014,KosalTosun2017,KosalAkyigitTosun2015}.
Universal similarity factorizations and real matrix
representations are treated in~\cite{KosalTosun2019}, while
singular value decomposition and generalized inverses are
studied in~\cite{ZhangJiangWangVasilev2024}.
We use this established algebraic framework to examine
unitary similarity and reduction to the naturally embedded
complex matrix algebra. In idempotent coordinates, the latter
problem asks whether the two components can be transformed
to the same complex matrix by the component action associated
with the chosen conjugation.

For the second and third conjugations, we characterize
reduction to complex form through nonsingular complex
symmetric and Hermitian positive definite intertwining
matrices, respectively. Our main results give explicit
reduction criteria for component pairs whose first
component is a scalar shift of a rank-one square-zero
matrix in arbitrary dimension. For this class, we
parametrize all admissible intertwining matrices and
reducing transformations. For the third conjugation,
we also determine the resulting complex matrix up to
unitary similarity. The positive definite construction
uses classical matrix interpolation~\cite{Pinkus2004}.

We also treat diagonal component pairs with arbitrary
multiplicities and give a spectral parametrization when one
component has simple spectrum. The representation-based
formulation distinguishes transformations preserving each
labeled component from those interchanging the components.
For simultaneously diagonalizable families, the component
description yields joint spectral invariants and stabilizer
groups.

The remainder of the paper is organized as follows. Section~2 introduces the algebra, its idempotent decomposition,
and its complex representation, and records the principal
conjugations and the corresponding unitary groups.
Section~3 develops the similarity and reduction criteria,
culminating in the rank-one square-zero classifications.
Section~4 treats structure-preserving transformations and
the unitary normalizer, and Section~5 studies simultaneous
diagonalization and joint spectral data.
\ref{app:condition-number} gives a quantitative
application of the coupled similarities to norm reduction
under a condition-number constraint.

\section{Preliminaries}

In this section, we fix notation and recall the
commutative quaternion algebra, its idempotent decomposition,
and its standard complex representation. We also record
the component formulas for the three principal adjoints
and the corresponding unitary groups.
Throughout the paper, we use the following notation.
For a complex matrix $X$, $\overline X$, $X^T$, and $X^H$
denote entrywise conjugation, transpose, and conjugate
transpose, respectively. For invertible $X$, write
$X^{-T}=(X^{-1})^T$ and $X^{-H}=(X^{-1})^H$.
We use $I_n$ for the identity matrix and $e_i$ for the
standard coordinate vectors.
For square matrices of order $n$, let $E_{ij}=e_ie_j^T$
denote the matrix unit whose only nonzero entry is one
in position $(i,j)$. For $\mathbb F=\mathbb C$
or $\Hc$, let $M_n(\mathbb F)$ denote the set of
$n\times n$ matrices with entries in $\mathbb F$.
For a complex matrix $X$, $\operatorname{rank}X$,
$\ker X$, and $\operatorname{ran}X$ denote its rank,
kernel, and range, respectively. We use $\tr$ for the
trace. Matrix inequalities $G>0$ and $G\succeq0$ always
mean Hermitian positive definiteness and positive
semidefiniteness, respectively. We write $\|X\|_2$ for the spectral norm of a complex matrix $X$. The Frobenius pairing is
$\langle X,Y\rangle_F=\tr(X^HY)$.
\subsection{The algebra and its idempotent decomposition}

Let
\[
\Hc=\{t+x\iu+y\ju+z\ku:t,x,y,z\in\mathbb R\},
\]
where the basis elements satisfy
\begin{equation}\label{eq:multiplication}
	\iu^2=\ku^2=-1,\qquad \ju^2=1,
	\qquad \iu\ju=\ju\iu=\ku,
	\qquad \ju\ku=\ku\ju=\iu,
	\qquad \ku\iu=\iu\ku=-\ju.
\end{equation}
Thus multiplication in $\Hc$ is associative and commutative. It is not the usual Hamilton quaternion multiplication. In particular, $\Hc$ contains zero divisors because
\[
(1+\ju)(1-\ju)=0.
\]

We identify $\mathbb C$ with the subalgebra
$\{a+b\iu:a,b\in\mathbb R\}$ of $\Hc$.

Write
\begin{equation}\label{eq:complex-decomposition}
	q=t+x\iu+y\ju+z\ku=c_1+\ju c_2,
	\qquad c_1=t+x\iu,\quad c_2=y+z\iu,
\end{equation}
where $c_1,c_2\in\mathbb C$. Since $\ju$ commutes with $\mathbb C$ and $\ju^2=1$, the idempotents
\[
e_+=\frac{1+\ju}{2},\qquad e_- =\frac{1-\ju}{2}
\]
satisfy
\[
e_+^2=e_+,\qquad e_-^2=e_-,\qquad e_+e_-=0,
\qquad e_++e_-=1.
\]
Consequently,
\begin{equation}\label{eq:idempotent-decomp}
	q=(c_1+c_2)e_+ +(c_1-c_2)e_-.
\end{equation}
The map
\[
q\longmapsto(q_+,q_-):=(c_1+c_2,c_1-c_2)
\]
is an algebra isomorphism from $\Hc$ onto $\mathbb C\oplus\mathbb C$.

For matrices, let $A\in\Hc^{m\times n}$ and write
\begin{equation}\label{eq:A-decomp}
	A=A_1+\ju A_2,\qquad A_1,A_2\in\mathbb C^{m\times n}.
\end{equation}
Define
\begin{equation}\label{eq:A-pm}
	A_+=A_1+A_2,\qquad A_-=A_1-A_2.
\end{equation}
Then $A=A_+e_++A_-e_-$, where the scalar idempotents act entrywise.

\subsection{The standard complex representation}
The following complex representation is standard in the
study of commutative quaternion matrices; see \cite{KosalTosun2014}:
\begin{equation}\label{eq:eta-scalar}
	\etaop(q)=
	\begin{pmatrix}
		c_1&c_2\\
		c_2&c_1
	\end{pmatrix}.
\end{equation}
For $A$ as in \eqref{eq:A-decomp}, define
\begin{equation}\label{eq:eta-matrix}
	\etaop(A)=
	\begin{pmatrix}
		A_1&A_2\\
		A_2&A_1
	\end{pmatrix}\in\mathbb C^{2m\times 2n}.
\end{equation}
The map $\etaop$ is complex-linear, injective, and multiplicative:
\begin{equation}\label{eq:eta-properties}
	\etaop(AB)=\etaop(A)\etaop(B),\qquad
	\etaop(A+B)=\etaop(A)+\etaop(B).
\end{equation}

For each positive integer $k$, let
\begin{equation}\label{eq:W}
	W_k=\frac{1}{\sqrt 2}
	\begin{pmatrix}
		I_k&I_k\\
		I_k&-I_k
	\end{pmatrix}.
\end{equation}
Then $W_k=W_{k}^H=W_{k}^{-1}$ and
\begin{equation}\label{eq:diagonalization}
	W_{m}^H\etaop(A)W_{n}=
	\begin{pmatrix}
		A_+&0\\
		0&A_-
	\end{pmatrix}.
\end{equation}
Equation \eqref{eq:diagonalization} is the matrix version of the isomorphism $\Hc\cong\mathbb C\oplus\mathbb C$.

The image of $\eta$ is the structured complex linear space
\begin{equation}\label{eq:image}
	\mathcal E_{m,n}:=\left\{
	\begin{pmatrix}X&Y\\Y&X\end{pmatrix}:X,Y\in\mathbb C^{m\times n}
	\right\}.
\end{equation}
When $m=n$, this space is a unital complex subalgebra
of $M_{2n}(\mathbb{C})$.
If
\[
K_m=\begin{pmatrix}0&I_m\\I_m&0\end{pmatrix},\qquad
K_n=\begin{pmatrix}0&I_n\\I_n&0\end{pmatrix},
\]
then
\begin{equation}\label{eq:K-fixed}
	\mathcal E_{m,n}=\{A\in\mathbb C^{2m\times 2n}:K_mA=AK_n\}.
\end{equation}
Thus, the image of $\eta$ is characterized by a fixed
block structure. In the square case, every invertible
matrix in this image commutes with $K_n$ and preserves
its two eigenspaces.

\subsection{Principal conjugations and induced complex adjoints}
In formulas for the complex representation of square matrices of order $n$, we abbreviate $W_n$ to $W$.

We use the three principal conjugations and the numbering
convention of~\cite[Section 2]{KosalTosun2014}.
For $q=c_1+\ju c_2$, these conjugations are given by
\begin{align}
	q^{(1)}&=\overline{c_1}+\ju\overline{c_2},\label{eq:conj1}\\
	q^{(2)}&=c_1-\ju c_2,\label{eq:conj2}\\
	q^{(3)}&=\overline{c_1}-\ju\overline{c_2}.\label{eq:conj3}
\end{align}
In the real basis, these are
\begin{align*}
	q^{(1)}&=t-x\iu+y\ju-z\ku,\\
	q^{(2)}&=t+x\iu-y\ju-z\ku,\\
	q^{(3)}&=t-x\iu-y\ju+z\ku.
\end{align*}

For a matrix $A=(a_{ab})\in\Hc^{m\times n}$, let $A^{(r)}=(a_{ab}^{(r)})$ and define
\begin{equation}\label{eq:dagger-r}
	A^{\dagger_r}:=(A^{(r)})^T,\qquad r=1,2,3.
\end{equation}
If $A=A_1+\ju A_2$, then
\begin{align}
	A^{\dagger_1}&=A_1^H+\ju A_2^H,\label{eq:dagger1}\\
	A^{\dagger_2}&=A_1^T-\ju A_2^T,\label{eq:dagger2}\\
	A^{\dagger_3}&=A_1^H-\ju A_2^H.\label{eq:dagger3}
\end{align}

Let
\[
J_n=\begin{pmatrix}I_{n}&0\\0&-I_{n}\end{pmatrix}.
\]
The following identities express the principal adjoints
in the complex representation and in idempotent coordinates.
They follow directly from the preceding definitions
and are included for later use.
\begin{proposition}\label{prop:induced-adjoints}
	For every $A\in\Hc^{n\times n}$,
	\begin{align}
		\etaop(A^{\dagger_1})&=\etaop(A)^H,\label{eq:sharp1-original}\\
		\etaop(A^{\dagger_2})&=J_n\etaop(A)^T J_n,\label{eq:sharp2-original}\\
		\etaop(A^{\dagger_3})&=J_n\etaop(A)^H J_n.\label{eq:sharp3-original}
	\end{align}
	Equivalently,
	\begin{align}
		W^H\etaop(A^{\dagger_1})W&=\diag(A_+^H,A_-^H),\label{eq:sharp1-diagonal}\\
		W^H\etaop(A^{\dagger_2})W&=\diag(A_-^T,A_+^T),\label{eq:sharp2-diagonal}\\
		W^H\etaop(A^{\dagger_3})W&=\diag(A_-^H,A_+^H).\label{eq:sharp3-diagonal}
	\end{align}
\end{proposition}

\begin{proof}
	The first three identities follow by substituting
	\eqref{eq:dagger1}--\eqref{eq:dagger3} into
	\eqref{eq:eta-matrix}. In particular,
	\[
	\etaop(A^{\dagger_2})
	=
	\begin{pmatrix}
		A_1^T&-A_2^T\\
		-A_2^T&A_1^T
	\end{pmatrix}
	=
	J_n\etaop(A)^T J_n.
	\]
	The identities for $\dagger_1$ and $\dagger_3$
	follow in the same way.
	
	Since $A_\pm=A_1\pm A_2$, the component pairs of
	$A^{\dagger_1}$, $A^{\dagger_2}$, and
	$A^{\dagger_3}$ are, respectively,
	\[
	(A_+^H,A_-^H),\qquad
	(A_-^T,A_+^T),\qquad
	(A_-^H,A_+^H).
	\]
	Applying \eqref{eq:diagonalization} to each adjoint
	yields the remaining identities.
\end{proof}

\subsection{Unitary matrices under the three conjugations}
Following~\cite{KosalTosun2014}, we consider unitarity
with respect to each of the three principal conjugations.
We use the term $r$-unitary to specify the conjugation
and introduce the corresponding notation for unitary
similarity below.
\begin{definition}
	Let $r\in\{1,2,3\}$. A square matrix $U\in\Hc^{n\times n}$ is called $r$-unitary if
	\begin{equation}\label{eq:r-unitary}
		UU^{\dagger_r}=U^{\dagger_r}U=I_n.
	\end{equation}
	Two matrices $A,B\in\Hc^{n\times n}$ are called $r$-unitarily similar if there exists an $r$-unitary $U$ such that
	\begin{equation}\label{eq:r-similarity}
		B=UAU^{\dagger_r}.
	\end{equation}
\end{definition}

Two finite families $(A_s)_{s=1}^m$ and $(B_s)_{s=1}^m$
in $M_n(\Hc)$ are simultaneously $r$-unitarily similar
if there exists a single $r$-unitary matrix $U$ such that
$B_s=UA_sU^{\dagger_r}$ for every $s$.

For square matrices over $\Hc$, the one-sided condition $UU^{\dagger_r}=I_n$ is equivalent to the two-sided condition in \eqref{eq:r-unitary}. Indeed, applying the injective representation $\etaop$ gives a right inverse relation between square complex matrices, which is automatically two-sided. In particular, every $r$-unitary matrix $U$ satisfies
$U^{\dagger_r}=U^{-1}$.

For $U\in\Hc^{n\times n}$, write
\[
U=U_1+\ju U_2,
\qquad U_1,U_2\in\mathbb C^{n\times n},
\]
and set
\[
U_\pm=U_1\pm U_2\in\mathbb C^{n\times n}.
\]
Throughout, $\U(n)$ denotes the complex unitary group,
and $\GL_n(\mathbb C)$ denotes the group of invertible
$n\times n$ complex matrices.

Expressing the unitary conditions
of~\cite{KosalTosun2014} in idempotent coordinates gives
the following characterization.
We include the elementary proof for completeness.
\begin{proposition}\label{thm:unitary-characterization}
	Let $U\in\Hc^{n\times n}$. Then:
	\begin{enumerate}[label=(\roman*),leftmargin=2em]
		\item $U$ is $1$-unitary if and only if $U_+$ and $U_-$ are complex unitary matrices.
		\item $U$ is $2$-unitary if and only if $U_+$ is invertible and
		\[
		U_-=U_+^{-T}.
		\]
		\item $U$ is $3$-unitary if and only if $U_+$ is invertible and
		\[
		U_-=U_+^{-H}.
		\]
	\end{enumerate}
\end{proposition}
\begin{proof}
	In the idempotent coordinates, the condition
	$UU^{\dagger_r}=I_n$ becomes, respectively,
	\[
	\begin{aligned}
		r=1:\quad&
		U_+U_+^H=U_-U_-^H=I_n,\\
		r=2:\quad&
		U_+U_-^T=U_-U_+^T=I_n,\\
		r=3:\quad&
		U_+U_-^H=U_-U_+^H=I_n.
	\end{aligned}
	\]
	The first condition is equivalent to
	$U_+,U_-\in\U(n)$. The second and third are equivalent
	to $U_+\in\GL_n(\mathbb C)$ together with
	$U_-=U_+^{-T}$ and $U_-=U_+^{-H}$, respectively.
\end{proof}

\section{Unitary similarity and reduction to complex form}
In this section, we first characterize unitary similarity
in terms of the two complex components and derive criteria
for reduction to complex form.
We then describe the associated intertwining
spaces and reducing transformations, before
obtaining explicit criteria for component pairs
with simple spectrum, diagonal components,
and scalar shifts of rank-one square-zero matrices.

The following theorem expresses unitary similarity
under the three principal conjugations in terms
of the two complex components.
\begin{theorem}\label{thm:similarity-components}
	Let $A,B\in\Hc^{n\times n}$, with
	\[
	A=A_1+\ju A_2,\quad B=B_1+\ju B_2,
	\qquad A_\pm=A_1\pm A_2,\quad B_\pm=B_1\pm B_2.
	\]
	Then the following statements hold.
	\begin{enumerate}[label=(\roman*),leftmargin=2em]
		\item $A$ and $B$ are $1$-unitarily similar if and only if there exist $U_+,U_-\in\U(n)$ such that
		\[
		B_+=U_+A_+U_+^H,\qquad B_-=U_-A_-U_-^H.
		\]
		\item $A$ and $B$ are $2$-unitarily similar if and only if there exists $P\in\GL_n(\mathbb C)$ such that
		\[
		B_+=PA_+P^{-1},\qquad B_-=P^{-T}A_-P^T.
		\]
		\item $A$ and $B$ are $3$-unitarily similar if and only if there exists $P\in\GL_n(\mathbb C)$ such that
		\[
		B_+=PA_+P^{-1},\qquad B_-=P^{-H}A_-P^H.
		\]
	\end{enumerate}
\end{theorem}
\begin{proof}
	Let
	\[
	U=U_+e_++U_-e_-.
	\]
	Since multiplication is componentwise in the idempotent
	decomposition, the relation $B=UAU^{\dagger_r}$ is
	equivalent to the corresponding pair of equations
	\[
	\begin{array}{lll}
		r=1:&
		B_+=U_+A_+U_+^H,&
		B_-=U_-A_-U_-^H,\\[2pt]
		r=2:&
		B_+=U_+A_+U_-^T,&
		B_-=U_-A_-U_+^T,\\[2pt]
		r=3:&
		B_+=U_+A_+U_-^H,&
		B_-=U_-A_-U_+^H.
	\end{array}
	\]
	
	Suppose first that $U$ is $r$-unitary.
	For $r=1$, Proposition~\ref{thm:unitary-characterization}
	implies that $U_+,U_-\in\U(n)$.
	For $r=2$, it gives
	$U_+\in\GL_n(\mathbb C)$ and $U_-=U_+^{-T}$.
	Setting $P=U_+$ yields
	\[
	B_+=PA_+P^{-1},
	\qquad
	B_-=P^{-T}A_-P^T.
	\]
	For $r=3$, we similarly have $U_-=U_+^{-H}$, and hence
	\[
	B_+=PA_+P^{-1},
	\qquad
	B_-=P^{-H}A_-P^H,
	\qquad P=U_+.
	\]
	This proves necessity in all three cases.
	
	Conversely, choose the prescribed unitary matrices
	$U_+,U_-$ in case~(i), and set
	\[
	(U_+,U_-)=
	\begin{cases}
		(P,P^{-T}),&\text{in case~(ii)},\\
		(P,P^{-H}),&\text{in case~(iii)}.
	\end{cases}
	\]
	Define
	\[
	U=U_+e_++U_-e_-.
	\]
	Proposition~\ref{thm:unitary-characterization} shows
	that $U$ is $r$-unitary in each case.
	The assumed component relations then imply
	$B=UAU^{\dagger_r}$ by uniqueness of the idempotent
	decomposition.
\end{proof}
\begin{corollary}\label{cor:finite-family}
	Let $A_s,B_s\in\Hc^{n\times n}$, $s=1,\ldots,m$,
	and fix $r\in\{1,2,3\}$.
	The families $(A_s)_{s=1}^m$ and $(B_s)_{s=1}^m$
	are simultaneously $r$-unitarily similar if and only if
	their complex components satisfy the corresponding
	componentwise similarity relations with a common pair
	$U_+,U_-\in\U(n)$ when $r=1$, or a common
	$P\in\GL_n(\mathbb C)$ when $r=2,3$.
\end{corollary}
\begin{proof}
	The necessity follows by expressing a common
	$r$-unitary transformation in idempotent coordinates.
	Conversely, the common component conjugators determine
	a single $r$-unitary matrix that simultaneously
	transforms each $A_s$ into $B_s$.
\end{proof}

For $r=2,3$, the component relations give a linear
formulation of the similarity problem. Define
\[
\mathcal L_2=
\left\{
P\in M_n(\mathbb C):
B_+P=PA_+,\quad
B_-^TP=PA_-^T
\right\},
\]
and
\[
\mathcal L_3=
\left\{
P\in M_n(\mathbb C):
B_+P=PA_+,\quad
B_-^HP=PA_-^H
\right\}.
\]
Then $A$ and $B$ are $r$-unitarily similar
if and only if $\mathcal L_r$ contains
a nonsingular matrix.

If $\mathcal L_r\ne\{0\}$, choose a complex basis
$P_1,\ldots,P_d$ of $\mathcal L_r$.
A nonsingular solution exists if and only if
\[
\det\left(\sum_{\ell=1}^d z_\ell P_\ell\right)
\]
is not identically zero as a polynomial in
$z_1,\ldots,z_d$.
If $\mathcal L_r=\{0\}$, no nonsingular solution exists.
Each nonsingular solution $P$ determines a conjugating
matrix through
\[
U=Pe_++P^{-T}e_-
\quad\text{for }r=2,
\qquad
U=Pe_++P^{-H}e_-
\quad\text{for }r=3.
\]
For finite families, the same criterion applies
after imposing the corresponding equations
for every pair $(A_s,B_s)$ on a common matrix $P$.
\subsection{Reduction to complex form}

We next determine when a commutative quaternion matrix
can be transformed into a complex matrix by
$r$-unitary similarity. Here and below, $M_n(\mathbb C)$ is identified with
the naturally embedded complex subalgebra of
$M_n(\Hc)$. A matrix belongs to this subalgebra if
and only if its two idempotent components coincide. 
We say that $A$ admits an $r$-unitary reduction to
complex form if there exists an $r$-unitary matrix $U$
such that
\[
UAU^{\dagger_r}\in M_n(\mathbb C).
\]
We abbreviate this property as $r$-reduction when the context is clear.
The following standard factorizations will be used
to construct such transformations. They follow from
the Takagi factorization and the existence of a
positive definite square root, respectively;
see \cite{HornJohnson2013}. 
\begin{lemma}\label{lem:symmetric-factor}
	Every nonsingular complex symmetric matrix
	$G\in M_n(\mathbb C)$ admits a factorization
	$G=P^TP$ with $P\in\GL_n(\mathbb C)$.
	Every Hermitian positive definite matrix
	$G\in M_n(\mathbb C)$ admits a factorization
	$G=P^HP$ with $P\in\GL_n(\mathbb C)$.
\end{lemma}

\begin{proof}
	Let $G$ be nonsingular and complex symmetric.
	By the Takagi factorization,
	\[
	G=V\Sigma V^T,
	\]
	where $V$ is unitary and $\Sigma$ is diagonal with
	strictly positive entries. Thus
	$P=\Sigma^{1/2}V^T$ is nonsingular and satisfies
	$P^TP=G$.
	
	If $G$ is Hermitian positive definite, its positive
	definite square root $P=G^{1/2}$ satisfies
	$P^HP=G$.
\end{proof}
The componentwise similarity conditions yield the
following criterion for reduction to complex form.
\begin{theorem}
	\label{thm:complex-reduction}
	Let $A=A_+e_++A_-e_-\in M_n(\Hc)$, where $A_+,A_-\in M_n(\mathbb C)$. For $r\in\{1,2,3\}$, there exists an $r$-unitary
	matrix $U$ such that
	\[
	UAU^{\dagger_r}\in M_n(\mathbb C)
	\]
	if and only if the corresponding condition below holds:
	\begin{enumerate}[label=(\roman*),leftmargin=2em]
		\item For $r=1$, the matrices $A_+$ and $A_-$
		are unitarily similar over $\mathbb C$.
		
		\item For $r=2$, there exists a nonsingular complex
		symmetric matrix $G\in M_n(\mathbb C)$ satisfying
		\begin{equation}\label{eq:complex-metric}
			A_-G=GA_+.
		\end{equation}
		
		\item For $r=3$, there exists a Hermitian positive
		definite matrix $G\in M_n(\mathbb C)$ satisfying
		\eqref{eq:complex-metric}.
	\end{enumerate}
\end{theorem}
\begin{proof}
	For $B\in M_n(\mathbb C)$, its two idempotent
	components satisfy $B_+=B_-=B$. For (i), Theorem~\ref{thm:similarity-components} requires that both components have a common unitary similarity representative, which is equivalent to their being unitarily similar. Explicitly, if $VA_-V^H=A_+$, take $U_+=I$ and $U_-=V$.
	
	For (ii), the same theorem requires a matrix $P\in\GL_n(\mathbb C)$ for which
	\[
	PA_+P^{-1}=P^{-T}A_-P^T.
	\]
	Multiplication on the left by $P^T$ and on the right by $P$ gives \eqref{eq:complex-metric} with $G=P^TP$. Conversely, factor a prescribed nonsingular symmetric solution by Lemma~\ref{lem:symmetric-factor} and reverse the calculation. Taking $U_+=P$, $U_-=P^{-T}$ constructs the reducing matrix.
	
	For (iii), replace transpose by conjugate transpose. Equality of the transformed components is equivalent to \eqref{eq:complex-metric} with $G=P^HP$, which is necessarily Hermitian positive definite. Conversely, such a solution factors as $P^HP$; take $U_+=P$, $U_-=P^{-H}$. In both coupled cases the complex representative is $B=PA_+P^{-1}$.
\end{proof}

The equation $A_-G=GA_+$ means that $G$ intertwines
$A_+$ and $A_-$. For $2$-unitary reduction, $G$ must
be complex symmetric and nonsingular, whereas for
$3$-unitary reduction, $G$ must be Hermitian positive definite.

The same argument applies to finite families.
A common $r$-unitary reduction exists precisely when
the component families are simultaneously unitarily
similar for $r=1$, or the equations
\[
A_{s,-}G=GA_{s,+},\qquad s=1,\ldots,m,
\]
admit a common nonsingular complex symmetric solution
for $r=2$, or a common Hermitian positive definite
solution for $r=3$.

The following example shows that a matrix may admit
both $2$-unitary and $3$-unitary reductions to complex
form without admitting a $1$-unitary reduction.

\begin{example}\label{ex:complex-reduction}

	Let
	\[
	A_+=\begin{pmatrix}1&0\\0&2\end{pmatrix},
	\qquad
	G=\begin{pmatrix}2&1\\1&2\end{pmatrix},
	\]
	and set
	\[
	A_-=GA_+G^{-1}
	=\frac13\begin{pmatrix}2&2\\-2&7\end{pmatrix},
	\qquad
	A=A_+e_++A_-e_-.
	\]
	The matrix $G$ is real symmetric positive definite,
	with eigenvalues $1$ and $3$, and satisfies
	$A_-G=GA_+$.
	Hence $A$ admits both $2$-unitary and $3$-unitary
	reductions to complex form.
	
	However, $A_+$ is normal, whereas $A_-$ is not, since
	\[
	A_-A_-^H-A_-^HA_-
	=
	\frac19\begin{pmatrix}0&20\\20&0\end{pmatrix}
	\ne0.
	\]
	Thus $A_+$ and $A_-$ are not unitarily similar,
	so $A$ admits no $1$-unitary reduction to complex form.
\end{example}

\subsection{Structured intertwining matrices and reducing transformations}
Related Hermitian and nonnegative-definite matrix equations
were studied by Khatri and Mitra~\cite{KhatriMitra1976}.
Here we study the homogeneous intertwining spaces associated
with reduction to complex form.

Let $C=A_+$ and $D=A_-$. Define
\[
\begin{aligned}
	\mathcal S(C,D)
	&=\{G\in M_n(\mathbb C):G^T=G,\ DG=GC\},\\
	\mathcal H(C,D)
	&=\{G\in M_n(\mathbb C):G^H=G,\ DG=GC\}.
\end{aligned}
\]
Then $\mathcal S(C,D)$ is a complex vector space,
whereas $\mathcal H(C,D)$ is a real vector space.
For component pairs $(C_s,D_s)$, $s=1,\ldots,m$,
the corresponding spaces of common solutions are
\[
\mathcal S=\bigcap_{s=1}^m\mathcal S(C_s,D_s),
\qquad
\mathcal H=\bigcap_{s=1}^m\mathcal H(C_s,D_s).
\]
The results below apply both to a single pair and
to a finite family. They characterize the admissible
intertwining matrices and describe all associated
reductions to complex form.

Let
\[
\mathcal S^\times=\{G\in\mathcal S:\det G\ne0\},
\qquad
\mathcal H_{++}=\{G\in\mathcal H:G>0\},
\]
and denote the complex orthogonal group by
\[
O(n,\mathbb C)=\{O\in M_n(\mathbb C):O^TO=I_n\}.
\]
For each $G\in\mathcal S^\times$, fix
$P_G\in\GL_n(\mathbb C)$ such that $P_G^TP_G=G$.

\begin{proposition}\label{thm:all-reducers}
	All simultaneous reducing matrices are parametrized
	as follows:
	\begin{enumerate}[label=(\roman*),leftmargin=2em]
		\item
		For $2$-unitary reduction,
		\[
		U=Pe_++P^{-T}e_-,
		\qquad P=OP_G,
		\qquad
		G\in\mathcal S^\times,\quad O\in O(n,\mathbb C).
		\]
		\item
		For $3$-unitary reduction,
		\[
		U=Pe_++P^{-H}e_-,
		\qquad P=VG^{1/2},
		\qquad
		G\in\mathcal H_{++},\quad V\in\U(n).
		\]
	\end{enumerate}
	In each case, the resulting complex matrices are
	$PC_sP^{-1}$.
\end{proposition}
\begin{proof}
	For $2$-unitary reduction, the plus component $P$
	of a reducing matrix satisfies
	\[
	P^TP=G\in\mathcal S^\times.
	\]
	For the chosen factor $P_G$, set $O=PP_G^{-1}$.
	Then
	\[
	O^TO=P_G^{-T}GP_G^{-1}=I_n,
	\]
	so $P=OP_G$ with $O\in O(n,\mathbb C)$.
	Conversely, every such $P$ satisfies $P^TP=G$.
	
	For $3$-unitary reduction, the corresponding condition is
	\[
	P^HP=G\in\mathcal H_{++}.
	\]
	Thus $V:=PG^{-1/2}$ is unitary and
	$P=VG^{1/2}$. Conversely, every such factor satisfies
	$P^HP=G$.
	
	In each case, the component relations reconstruct
	an $r$-unitary matrix that simultaneously reduces
	the family to the complex representatives
	$PC_sP^{-1}$. Since every reducing matrix determines
	an admissible $G$ in this way, the formulas give
	all reducing matrices.
\end{proof}
If $\mathcal S^\times$ is nonempty, it is relatively
open and dense in $\mathcal S$, since its complement
is the zero set of a nonzero determinant polynomial.
If $\mathcal H_{++}$ is nonempty, it is a relatively
open convex cone in $\mathcal H$.

Suppose that $\mathcal S\ne\{0\}$, and let
$G_1,\ldots,G_d$ be a complex basis of $\mathcal S$.
Then $\mathcal S$ contains a nonsingular matrix
if and only if
\[
f(z_1,\ldots,z_d)
=
\det\left(\sum_{a=1}^d z_aG_a\right)
\]
is not identically zero.
It is not enough to test the basis matrices individually:
all of them may be singular even though a nonsingular
linear combination exists. For example,
$E_{11},E_{22}\in M_2(\mathbb C)$ are singular,
but $E_{11}+E_{22}=I_2$.
If $\mathcal S=\{0\}$, no nonsingular solution exists.

For $3$-unitary reduction, the existence of a
positive definite matrix in $\mathcal H$ is
equivalent to feasibility of
\[
G\in\mathcal H,\qquad G\succeq I_n.
\]
Indeed, any positive definite $G\in\mathcal H$
can be divided by its smallest eigenvalue to
satisfy this inequality, since the intertwining
equations are homogeneous.
If $H_1,\ldots,H_d$ is a real basis of $\mathcal H$,
the condition becomes the linear matrix inequality
\[
\sum_{a=1}^d \theta_aH_a\succeq I_n,
\qquad \theta_1,\ldots,\theta_d\in\mathbb R.
\]

The following proposition provides a semidefinite certificate
for the infeasibility of the positive definite intertwining
condition.
For background on linear matrix inequalities and semidefinite
feasibility, see Boyd et al.~\cite{BoydEtAl1994}.
\begin{proposition}\label{thm:positive-alternative}
	Let $\mathcal H$ be the real vector space of Hermitian
	intertwining matrices defined above.
	Then $\mathcal H$ contains no positive definite matrix
	if and only if there exists a Hermitian matrix $Z$ such that
	\[
	Z\succeq0,\qquad
	\operatorname{tr}Z=1,\qquad
	\operatorname{tr}(ZG)=0
	\quad\text{for every }G\in\mathcal H.
	\]
	Equivalently, if $H_1,\ldots,H_d$ is a real basis of
	$\mathcal H$, the last condition can be replaced by
	\[
	\operatorname{tr}(ZH_a)=0,
	\qquad a=1,\ldots,d.
	\]
\end{proposition}
\begin{proof}
	Let $\mathcal P$ denote the cone of Hermitian positive
	definite matrices in the real vector space of Hermitian
	matrices. If $G\in\mathcal H$ is positive definite and
	$0\ne Z\succeq0$, then
	\[
	\operatorname{tr}(ZG)>0.
	\]
	Hence a matrix $Z$ satisfying the stated certificate
	cannot exist when $\mathcal H$ contains a positive
	definite matrix.
	
	Conversely, suppose that $\mathcal H\cap\mathcal P=\varnothing$.
	Since $\mathcal H$ is a linear subspace and $\mathcal P$ is
	an open convex cone, the finite-dimensional separation
	theorem gives a nonzero real-linear functional $f$ on the
	Hermitian matrices such that
	\[
	f(G)=0\quad(G\in\mathcal H),
	\qquad
	f(P)\ge0\quad(P\in\mathcal P).
	\]
	Every real-linear functional on the Hermitian matrices has
	the form
	\[
	f(X)=\operatorname{tr}(ZX)
	\]
	for a Hermitian matrix $Z$. The nonnegativity of $f$ on
	$\mathcal P$ implies $Z\succeq0$: for every $x\in\mathbb C^n$,
	\[
	x^HZx=\operatorname{tr}(Zxx^H)
	=\lim_{\varepsilon\downarrow0}
	f(xx^H+\varepsilon I_n)\ge0.
	\]
	Since $f$ is nonzero, $Z\ne0$, and therefore
	$\operatorname{tr}Z>0$. Normalizing $Z$ by its trace gives
	$\operatorname{tr}Z=1$ while preserving
	$\operatorname{tr}(ZG)=0$ for all $G\in\mathcal H$.
	This is the required certificate.
\end{proof}

\subsection{Spectral criteria for simple-spectrum and diagonal pairs}
Let $C,D\in M_n(\mathbb C)$, and suppose that $C$
has $n$ distinct eigenvalues $\lambda_1,\ldots,\lambda_n$.
A necessary condition for $2$-unitary or $3$-unitary
reduction is that $D$ have the same eigenvalues.
Under this condition, both matrices are diagonalizable,
and we may choose $S,T\in\GL_n(\mathbb C)$ such that
\[
C=S\Lambda S^{-1},
\qquad
D=T\Lambda T^{-1},
\qquad
\Lambda=\diag(\lambda_1,\ldots,\lambda_n).
\]
\begin{proposition}\label{prop:simple-metrics}
	Under the preceding assumptions, all solutions of
	$DG=GC$ are given by
	\[
	G=T\diag(z_1,\ldots,z_n)S^{-1},
	\qquad (z_1,\ldots,z_n)\in\mathbb C^n.
	\]
	Such a solution is nonsingular if and only if
	$z_i\ne0$ for every $i$.
	
	Consequently, $2$-unitary reduction is possible
	if and only if this expression is symmetric for
	some choice of nonzero parameters $z_1,\ldots,z_n$.
	Similarly, $3$-unitary reduction is possible
	if and only if this expression is Hermitian
	positive definite for some choice of the parameters.
	
	Moreover,
	\[
	\dim_{\mathbb C}\mathcal S(C,D)\le n,
	\qquad
	\dim_{\mathbb R}\mathcal H(C,D)\le n.
	\]
\end{proposition}
\begin{proof}
	The intertwining equation implies that $T^{-1}GS$ commutes with $\Lambda$. Since the diagonal entries of $\Lambda$ are distinct, $T^{-1}GS$ is diagonal. The resulting matrix $G$ is nonsingular if and only if every $z_i$ is nonzero. This proves the parametrization and feasibility criteria. The dimension bound for the Hermitian subspace follows because real-linearly independent Hermitian matrices are complex-linearly independent. Indeed, write a complex dependence as $A+\iu B=0$, where $A$ and $B$ are real linear combinations of these Hermitian matrices. Taking conjugate transposes gives $A-\iu B=0$, whence $A=B=0$. The ambient complex intertwiner space has dimension $n$.
\end{proof}
Equality of the spectra is necessary but not sufficient
for either reduction. Under the simple-spectrum
assumption, the remaining conditions are precisely
the symmetry and nonsingularity requirements for
$2$-unitary reduction, or Hermitian positive
definiteness for $3$-unitary reduction.

We next consider the case in which both components are
diagonal in the given coordinates, allowing arbitrary
eigenvalue multiplicities.

Suppose that both components are diagonal in the
given coordinates:
\[
C=\diag(c_1,\ldots,c_n),
\qquad
D=\diag(d_1,\ldots,d_n),
\]
where repeated eigenvalues are permitted.
For $\alpha,\beta\in\mathbb C$, define
\[
I_{\alpha\beta}
=
\{i\in\{1,\ldots,n\}:c_i=\alpha,\ d_i=\beta\},
\qquad
m_{\alpha\beta}=|I_{\alpha\beta}|.
\]

\begin{theorem}\label{thm:diagonal-reduction}
	Let $C,D$ and $m_{\alpha\beta}$ be as defined above.
	Then the following statements hold.
	\begin{enumerate}[label=(\roman*),leftmargin=2em]
		\item $1$-reduction holds if and only if the multisets $\{c_i\}$ and $\{d_i\}$ agree.
		\item $2$-reduction holds if and only if
		\[
		m_{\alpha\beta}=m_{\beta\alpha}\qquad\text{for every }\alpha\ne\beta.
		\]
		\item $3$-reduction holds if and only if $c_i=d_i$ for every $i$. That is, $C=D$.
	\end{enumerate}
\end{theorem}
\begin{proof}
	Part (i) is the unitary classification of diagonal matrices. For (ii), the entry equations are
	\[
	(d_i-c_j)g_{ij}=0.
	\]
	Symmetry also imposes $(d_j-c_i)g_{ij}=0$. Hence a nonzero entry connects only the groups $(\alpha,\beta)$ and $(\beta,\alpha)$. On $I_{\alpha\alpha}$, the solution has an arbitrary symmetric block. On $I_{\alpha\beta}\cup I_{\beta\alpha}$ for $\alpha\ne\beta$, it has the form $\begin{pmatrix}0&B\\B^T&0\end{pmatrix}$, where $B$ has size $m_{\alpha\beta}\times m_{\beta\alpha}$. This block is nonsingular precisely when $B$ is square and nonsingular. Since all other blocks vanish, the required nonsingular solution exists exactly when the two multiplicities agree for every $\alpha\ne\beta$.
	
	For (iii), if $G$ is positive definite, then $g_{ii}>0$
	for every $i$. The diagonal entry equation therefore implies
	$d_i=c_i$ for every $i$. Conversely, if $C=D$, then $G=I_n$ is a positive definite solution. The entry equations then show that all positive definite solutions are block diagonal with respect to the groups of equal $c_i$.
\end{proof}
The block description in the proof also gives all
symmetric solutions. On each $I_{\alpha\alpha}$, choose an
arbitrary symmetric block. For each unordered pair
$\{\alpha,\beta\}$ with $\alpha\ne\beta$, choose
$B_{\alpha\beta}\in
\mathbb C^{m_{\alpha\beta}\times m_{\beta\alpha}}$
and place the block
\[
\begin{pmatrix}
	0&B_{\alpha\beta}\\
	B_{\alpha\beta}^T&0
\end{pmatrix}
\]
on $I_{\alpha\beta}\cup I_{\beta\alpha}$.
All other blocks vanish. A solution is nonsingular exactly
when every diagonal symmetric block and every
$B_{\alpha\beta}$ is square and nonsingular.

The following examples, together with
Example~\ref{ex:complex-reduction}, distinguish
the three notions of reduction to complex form.

\begin{example}
	Let $C=\diag(1,2),\ D=\diag(2,1)$.
	The matrices $C$ and $D$ are unitarily similar.
	Moreover,
	\[
	G=\begin{pmatrix}0&1\\1&0\end{pmatrix}
	\]
	is symmetric and nonsingular and satisfies $DG=GC$.
	Thus both $1$-unitary and $2$-unitary reduction
	are possible.
	However, every Hermitian solution of $DG=GC$
	has zero diagonal and therefore cannot be positive
	definite. Hence $3$-unitary reduction is impossible.
	The matrix $Z=I_2/2$ also gives the certificate
	in Proposition~\ref{thm:positive-alternative}.
	
	Next, let $C=\diag(1,2,3),\ D=\diag(2,3,1)$.
	Again, $C$ and $D$ are unitarily similar.
	The coordinate pairs are $(1,2)$, $(2,3)$, and $(3,1)$,
	with no reversed pair present. Consequently, the only
	symmetric solution of $DG=GC$ is zero.
	Thus $1$-unitary reduction is possible, whereas
	neither $2$-unitary nor $3$-unitary reduction is possible.
\end{example}
Thus neither $1$-unitary nor $2$-unitary reducibility
implies the other, and neither implies $3$-unitary
reducibility. Example~\ref{ex:complex-reduction}
also shows that $3$-unitary reducibility does not
imply $1$-unitary reducibility.
\subsection{Reduction criteria for diagonal component pairs}
We now consider component pairs for which the first
component is a nondiagonalizable $2\times2$ matrix.
Let
\[
N=\begin{pmatrix}0&1\\0&0\end{pmatrix},
\qquad
C=\lambda I_2+tN,
\qquad
D=\lambda I_2+tF,
\]
where $\lambda\in\mathbb C$, $t>0$, and
$F\in M_2(\mathbb C)$.
By the Schur decomposition, every nonscalar
$2\times2$ complex matrix with a repeated eigenvalue
is unitarily similar to such a matrix $C$.

Either $2$-unitary or $3$-unitary reduction requires
a nonsingular solution of $DG=GC$, equivalently
$FG=GN$. Thus $F$ must be similar to $N$.
We therefore assume
\[
F=\begin{pmatrix}a&b\\c&-a\end{pmatrix}\ne0,
\qquad a^2+bc=0.
\]
If this condition fails, neither reduction is possible.
We first establish the criteria for this component
pair and then describe the coordinate changes needed
for an arbitrary nondiagonalizable first component
of order two.

\begin{theorem}\label{thm:jordan-reduction}
	For the component pair $C,D$ defined above:
	\begin{enumerate}[label=(\roman*),leftmargin=2em]
		\item
		$2$-unitary reduction to complex form is possible
		if and only if $b\ne0$ or $F=N^T$.
		\item
		$3$-unitary reduction to complex form is possible
		if and only if $b\in(0,\infty)$.
	\end{enumerate}
\end{theorem}

\begin{proof}
	In case $(i)$, write
	\[
	G=\begin{pmatrix}x&y\\y&z\end{pmatrix},
	\qquad \delta=xz-y^2\ne0.
	\]
	Then
	\[
	GNG^{-1}
	=
	\frac1\delta
	\begin{pmatrix}
		-xy&x^2\\
		-y^2&xy
	\end{pmatrix}.
	\]
	If $x\ne0$, comparison with $F$ shows $b\ne0$ and
	\begin{equation}\label{eq:jordan-symmetric}
		G=x
		\begin{pmatrix}
			1&-a/b\\
			-a/b&1/b+a^2/b^2
		\end{pmatrix},
		\qquad x\in\mathbb C\setminus\{0\}.
	\end{equation}
	Conversely, every matrix in
	\eqref{eq:jordan-symmetric} has determinant
	$x^2/b\ne0$ and satisfies $FG=GN$.
	If $x=0$, nonsingularity implies $y\ne0$,
	and the displayed product equals $N^T$.
	For $F=N^T$, all nonsingular symmetric solutions are
	\[
	G=\begin{pmatrix}0&y\\y&z\end{pmatrix},
	\qquad y,z\in\mathbb C,\quad y\ne0.
	\]
	This proves part~(i) and describes all its admissible
	intertwining matrices.
	
	As for case $(ii)$, we let
	\[
	G=\begin{pmatrix}x&y\\\overline y&z\end{pmatrix}
	\succ0.
	\]
	Then $x>0$ and $\delta=xz-|y|^2>0$, and
	\[
	GNG^{-1}
	=
	\frac1\delta
	\begin{pmatrix}
		-x\overline y&x^2\\
		-\overline y^{\,2}&x\overline y
	\end{pmatrix}.
	\]
	Comparison with $F$ yields $b=x^2/\delta>0$ and
	\begin{equation}\label{eq:jordan-positive}
		G=x
		\begin{pmatrix}
			1&-\overline a/b\\
			-a/b&1/b+|a|^2/b^2
		\end{pmatrix},
		\qquad x>0.
	\end{equation}
	Conversely, when $b>0$, every matrix in
	\eqref{eq:jordan-positive} is Hermitian with
	positive leading principal minors
	$x$ and $x^2/b$.
	It is therefore positive definite and satisfies
	$FG=GN$, since $c=-a^2/b$.
	This proves part~(ii) and gives all positive
	definite Hermitian intertwining matrices.
\end{proof}

\begin{corollary}
	Under the assumptions above, suppose that $b>0$, and set
	\[
	P_0=
	\begin{pmatrix}
		1 & -\overline{a}/b\\
		0 & b^{-1/2}
	\end{pmatrix}.
	\]
	Then the $3$-unitary matrix
	\[
	U_0=P_0e_++P_0^{-H}e_-
	\]
	satisfies
	\[
	U_0AU_0^{\dagger_3}
	=\lambda I_2+t\sqrt{b}\,N.
	\]
\end{corollary}

\begin{proof}
	Direct calculation shows that
	\[
	P_0^HP_0=
	\begin{pmatrix}
		1 & -\overline{a}/b\\
		-a/b & 1/b+|a|^2/b^2
	\end{pmatrix}
	=:G_0.
	\]
	By \eqref{eq:jordan-positive}, $G_0$ is a positive
	definite solution of $DG=GC$. Consequently,
	\[
	P_0CP_0^{-1}=P_0^{-H}DP_0^H.
	\]
	Since
	\[
	P_0NP_0^{-1}=\sqrt{b}\,N,
	\]
	both components of $U_0AU_0^{\dagger_3}$ equal
	$\lambda I_2+t\sqrt{b}\,N$.
\end{proof}

Moreover, all positive definite Hermitian solutions
of $DG=GC$ are $G=xG_0$, where $x>0$.
Since $P_0^HP_0=G_0$, all $3$-unitary matrices
reducing $A$ to complex form are
\[
U=Pe_++P^{-H}e_-,
\qquad
P=\sqrt{x}\,VP_0,
\qquad
x>0,\quad V\in\U(2).
\]
The corresponding reduced matrices are
\[
UAU^{\dagger_3}
=V\bigl(\lambda I_2+t\sqrt{b}\,N\bigr)V^H.
\]
For an arbitrary pair $C_0,D_0\in M_2(\mathbb C)$ with
$C_0$ nonscalar and having the repeated eigenvalue $\lambda$,
choose $Q\in\U(2)$ such that
\[
QC_0Q^H=\lambda I_2+tN,\qquad t>0.
\]
The corresponding second component is
\[
D=\overline QD_0Q^T,\quad r=2,
\qquad
D=QD_0Q^H,\quad r=3.
\]
Apply the preceding criteria to $F=(D-\lambda I_2)/t$.
If the subsequent reducing matrix has plus component $P$,
the full transformation has plus component $PQ$ and minus
component $(PQ)^{-T}$ or $(PQ)^{-H}$, respectively.
For $r=2$, the two components transform according to
\[
C\mapsto QCQ^H,\qquad D\mapsto \overline{Q}D Q^T.
\]

Ordinary similarity of $C$ and $D$ does not suffice for
reduction to complex form. For example, if $F=cN^T$ with
$c\ne0$, then $F$ is similar to $N$, but $2$-unitary reduction
holds only when $c=1$, and $3$-unitary reduction never holds.
For $F=bN$ with $b\ne0$, $2$-unitary reduction always holds,
whereas $3$-unitary reduction holds exactly when $b\in(0,\infty)$.

The following example shows explicit reducing matrices
for a pair of nonnormal components.

\begin{example}
	Let
	\[
	C=\begin{pmatrix}0&1\\0&0\end{pmatrix},
	\qquad
	D=\begin{pmatrix}1&2\\-1/2&-1\end{pmatrix}.
	\]
	Both matrices are nonzero and nilpotent, and hence neither
	is normal. The positive definite matrix
	\[
	G=\begin{pmatrix}1&-1/2\\-1/2&3/4\end{pmatrix}
	\]
	satisfies $DG=GC$. Set
	\[
	P=\begin{pmatrix}1&-1/2\\0&1/\sqrt2\end{pmatrix}.
	\]
	Then
	\[
	P^HP=G,
	\qquad
	PCP^{-1}=P^{-H}DP^H
	=\begin{pmatrix}0&\sqrt2\\0&0\end{pmatrix}.
	\]
	Thus the component pair admits $3$-unitary reduction
	to complex form. Since $P$ is real, it also defines a $2$-unitary reduction.
\end{example}

\subsection{Reduction criteria for rank-one square-zero matrices}
We extend the preceding analysis to component pairs
whose nilpotent parts have rank one and square zero.
Assume that $n\ge2$, let $x=e_1$ and $y=e_2$ be the first two
standard basis vectors of $\mathbb C^n$, and set
\[
N_n=xy^T=E_{12},\qquad
C=\lambda I_n+tN_n,\qquad
D=\lambda I_n+tF,
\]
where $\lambda\in\mathbb C$, $t>0$, and
$F\in M_n(\mathbb C)$.

For either $2$- or $3$-unitary reduction to complex form,
$C$ and $D$ must be similar. Thus $F$ must be similar
to $N_n$, which is equivalent to
\[
\operatorname{rank}F=1,\qquad F^2=0.
\]
Indeed, these conditions specify a nilpotent Jordan form
consisting of one block of size two and $n-2$ blocks
of size one. Throughout this subsection, we assume that
$\operatorname{rank}F=1$ and $F^2=0$.

In this subsection, $b>0$ means that $b$ is a positive real number.
Both components are nonnormal, since their nilpotent
parts are nonzero and a normal nilpotent matrix
must vanish. We give explicit criteria for the two
reductions and describe the corresponding symmetric
and positive definite intertwining matrices.
The prescribed-action equation $GV=Y_0$ is a structured
mapping problem. Single-vector mappings for Lie and Jordan
algebras associated with scalar products are studied by
Mackey, Mackey, and Tisseur~\cite{MackeyMackeyTisseur2008}.
Adhikari and Alam~\cite{AdhikariAlam2014} treat the corresponding
multiple-vector problem, including existence and
parametrization of complex symmetric solutions.
The following lemma gives a block completion formula
and establishes when a nonsingular symmetric completion exists.

\begin{lemma}\label{lem:symmetric-columns}
	Let $V,Y_0\in\mathbb C^{n\times k}$, where
	$1\le k\le n$ and $\operatorname{rank}V=k$.
	There exists a nonsingular complex symmetric matrix
	$G$ satisfying $GV=Y_0$ if and only if
	\[
	\operatorname{rank}Y_0=k,
	\qquad
	V^TY_0=Y_0^TV.
	\]
	
	If $V^TY_0$ is symmetric, choose
	$R\in\mathbb C^{n\times(n-k)}$ such that
	$T=[V\ R]$ is nonsingular.
	Then all complex symmetric solutions of $GV=Y_0$
	are given by
	\begin{equation}\label{eq:symmetric-completion}
		G=T^{-T}
		\begin{pmatrix}
			V^TY_0 & Y_0^TR\\
			R^TY_0 & H
		\end{pmatrix}
		T^{-1},
		\qquad
		H\in\mathbb C^{(n-k)\times(n-k)},\quad H^T=H.
	\end{equation}
	Such a solution is nonsingular if and only if
	the middle block matrix is nonsingular.
	When $k=n$, the blocks involving $R$ and $H$
	are omitted.
\end{lemma}
\begin{proof}
	Suppose that $G$ is a nonsingular symmetric matrix
	satisfying $GV=Y_0$. Then
	$\operatorname{rank}Y_0=\operatorname{rank}V=k$, and
	\[
	V^TY_0=V^TGV
	\]
	is symmetric.
	
	Now assume that $V^TY_0$ is symmetric.
	Choose $R$ such that $T=[V\ R]$ is nonsingular.
	The equation $GV=Y_0$ prescribes the first $k$ columns
	of $T^TGT$, while symmetry prescribes the corresponding
	rows. Consequently, all symmetric solutions have
	the form \eqref{eq:symmetric-completion}.
	
	It remains to show that a nonsingular solution exists
	when $\operatorname{rank}Y_0=k$. Write
	\[
	A=V^TY_0,\qquad B=Y_0^TR.
	\]
	Since
	\[
	\begin{pmatrix}A\\B^T\end{pmatrix}=T^TY_0,
	\]
	this block column has rank $k$.
	By a congruence in the first $k$ coordinates, we may
	assume that
	\[
	A=\begin{pmatrix}I_p&0\\0&0_q\end{pmatrix},
	\qquad p+q=k.
	\]
	Partition the transformed matrix $B$ as
	\[
	B=\begin{pmatrix}B_1\\B_0\end{pmatrix},
	\qquad B_0\in\mathbb C^{q\times(n-k)}.
	\]
	The full column rank of
	$\begin{pmatrix}A\\B^T\end{pmatrix}$
	implies that $B_0$ has row rank $q$.
	Indeed, if $B_0^Tz=0$, then
	$\begin{pmatrix}0\\z\end{pmatrix}$
	belongs to the kernel of this block column,
	and hence $z=0$.
	
	Thus $q\le n-k$, and a change of basis in the last
	$n-k$ coordinates makes $B_0=[I_q\ 0]$.
	The resulting symmetric block matrix is
	\[
	\begin{pmatrix}
		I_p&0&B_1\\
		0&0_q&B_0\\
		B_1^T&B_0^T&H
	\end{pmatrix}.
	\]
	Eliminating $B_1$ by congruence replaces the lower-right
	block by $H-B_1^TB_1$, which remains an arbitrary
	symmetric matrix. Choose the block to be
	\[
	\begin{pmatrix}
		0_q&0\\
		0&I_{n-k-q}
	\end{pmatrix}.
	\]
	The resulting matrix is
	\[
	I_p\oplus
	\begin{pmatrix}0&I_q\\I_q&0\end{pmatrix}
	\oplus I_{n-k-q},
	\]
	and is therefore nonsingular.
	Reversing the congruence transformations gives
	a nonsingular symmetric completion.
	Empty blocks are omitted throughout.
\end{proof}

\begin{theorem}\label{thm:rankone-symmetric}
	Let $x=e_1$, $y=e_2$, and $N_n=xy^T$.
	Suppose that $F\in M_n(\mathbb C)$ satisfies
	$\operatorname{rank}F=1$ and $F^2=0$.
	Then the component pair
	\[
	C=\lambda I_n+tN_n,\qquad D=\lambda I_n+tF,
	\qquad \lambda\in\mathbb C,\quad t>0,
	\]
	admits $2$-unitary reduction to complex form
	if and only if
	\begin{equation}\label{eq:rankone-symmetric-test}
		F=N_n^T
		\quad\text{or}\quad
		\bigl(
		F(I_n-xx^T)\ne0
		\ \text{and}\
		(I_n-yy^T)F\ne0
		\bigr).
	\end{equation}
	For a factorization $F=uv^T$ with nonzero vectors
	$u,v\in\mathbb C^n$, the second alternative is equivalent
	to requiring that $x,v$ be linearly independent and
	that $u,y$ be linearly independent.
\end{theorem}
\begin{proof}
	Write $F=uv^T$, where $u,v\in\mathbb C^n$ are nonzero
	and $v^Tu=0$.
	By the symmetric intertwining criterion, the required
	reduction exists if and only if there is a nonsingular
	symmetric matrix $G$ satisfying
	\[
	FG=GN_n.
	\]
	Since $G$ is symmetric, this equation becomes
	\[
	u(Gv)^T=(Gx)y^T.
	\]
	Both sides are nonzero rank-one matrices.
	Equality of their column spaces gives
	$Gx=\alpha u$ for some $\alpha\ne0$.
	Substitution then yields $Gv=\alpha y$.
	Thus the intertwining equation is equivalent to
	\[
	Gx=\alpha u,\qquad Gv=\alpha y,
	\qquad \alpha\ne0.
	\]
	
	Suppose first that $x$ and $v$ are linearly independent.
	Since $G$ is nonsingular, $u$ and $y$ must also be
	linearly independent.
	Conversely, assume that both pairs are linearly
	independent. Set
	\[
	V=[x\ v],\qquad Y_0=\alpha[u\ y],
	\qquad \alpha\ne0.
	\]
	Then $V$ and $Y_0$ have full column rank, and
	\[
	V^TY_0
	=\alpha
	\begin{pmatrix}
		x^Tu & 0\\
		0 & v^Ty
	\end{pmatrix}
	\]
	is symmetric, because $x^Ty=0$ and $v^Tu=0$.
	Lemma~\ref{lem:symmetric-columns} therefore gives
	a nonsingular symmetric matrix $G$ satisfying
	$GV=Y_0$, as required.
	
	Next we suppose that $v=\beta x$ for some $\beta\ne0$.
	The two prescribed actions of $G$ imply
	\[
	\alpha y=Gv=\beta Gx=\alpha\beta u.
	\]
	Hence $\beta u=y$, and therefore
	$F=uv^T=yx^T=N_n^T$.
	Conversely, when $F=N_n^T$, the intertwining equation
	is equivalent to
	\[
	Gx=\gamma y,\qquad \gamma\ne0.
	\]
	By Lemma~3.14 with $V=x$ and $Y_0=\gamma y$,
	a nonsingular symmetric solution exists, since $x^Ty=0$.
	Finally,
	\[
	F(I_n-xx^T)=u\bigl((I_n-xx^T)v\bigr)^T,
	\qquad
	(I_n-yy^T)F=\bigl((I_n-yy^T)u\bigr)v^T.
	\]
	These matrices are nonzero precisely when $x$ and $v$
	are linearly independent and $u$ and $y$ are linearly independent.
	This proves \eqref{eq:rankone-symmetric-test}.
	All nonsingular symmetric intertwining matrices are obtained
	by applying Lemma~\ref{lem:symmetric-columns} to these
	prescribed-action equations: use $V=[x\ v]$ and
	$Y_0=\alpha[u\ y]$, $\alpha\ne0$, in the independent
	case, and $V=x$, $Y_0=\gamma y$, $\gamma\ne0$,
	when $F=N_n^T$.
\end{proof}
The positive definite interpolation problem used below
is covered by Pinkus~\cite[Theorem 2.1]{Pinkus2004}.
We specialize this criterion to the prescribed-action
equations arising from the rank-one intertwining relation
and give an explicit parametrization of the admissible
positive definite matrices.
\begin{theorem}\label{thm:rankone-positive}
	Suppose that $F\in M_n(\mathbb C)$ satisfies
	$\operatorname{rank}F=1$ and $F^2=0$.
	The component pair
	\[
	C=\lambda I_n+tN_n,\qquad D=\lambda I_n+tF,
	\qquad \lambda\in\mathbb C,\quad t>0,
	\]
	admits $3$-unitary reduction to complex form
	if and only if
	\begin{equation}\label{eq:rankone-positive-test}
		b:=x^HFy=\operatorname{tr}(N_n^HF)\in(0,\infty).
	\end{equation}
	
	When $b>0$, choose a factorization $F=uv^H$
	with $u,v\ne0$, and set
	\[
	a=x^Hu,\qquad
	V=[x\ v],\qquad
	Y_0=\left[\frac{u}{a}\ \frac{y}{\overline a}\right],
	\qquad
	M=V^HY_0
	=\operatorname{diag}\left(1,\frac{b}{|a|^2}\right).
	\]
	Here $a\ne0$. Let
	$Z\in\mathbb C^{n\times(n-2)}$ have orthonormal columns
	spanning $\ker V^H$.
	Then all Hermitian positive definite matrices
	satisfying $FG=GN_n$ are precisely
	\begin{equation}\label{eq:rankone-all-positive}
		G=\rho Y_0M^{-1}Y_0^H+ZHZ^H,
		\qquad
		\rho>0,\qquad
		H\in M_{n-2}(\mathbb C),\quad H=H^H>0.
	\end{equation}
	For $n=2$, the term involving $Z$ and $H$ is omitted.
\end{theorem}

\begin{proof}
	Let $F=uv^H$, where $u,v\ne0$ and $v^Hu=0$.
	The required reduction exists if and only if
	there is a Hermitian positive definite matrix $G$
	satisfying $FG=GN_n$.
	
	Suppose first that such a matrix $G$ exists.
	Since $G$ is Hermitian, the intertwining equation is
	\[
	u(Gv)^H=(Gx)y^H.
	\]
	Equality of these nonzero rank-one matrices implies
	\[
	Gx=\alpha u,\qquad
	Gv=\overline\alpha y
	\]
	for some $\alpha\ne0$.
	Put $a=x^Hu$ and $d=v^Hy$.
	Positive definiteness yields
	\[
	\alpha a=x^HGx>0,\qquad
	\overline\alpha d=v^HGv>0.
	\]
	Their product is $|\alpha|^2ad$, hence
	\[
	b=x^HFy=ad\in(0,\infty).
	\]
	
	Conversely, suppose that $b>0$.
	Then $a\ne0$ and $d\ne0$.
	The vectors $x$ and $v$ are linearly independent.
	Otherwise $v$ would be proportional to $x$, giving
	$d=v^Hy=0$.
	Thus $V=[x\ v]$ has full column rank.
	By $x^Hy=0$ and $v^Hu=0$, we obtain
	\[
	V^HY_0
	=\operatorname{diag}\left(1,\frac{b}{|a|^2}\right)
	=M>0.
	\]
	
	For a positive definite solution, the relation
	$\alpha a>0$ implies
	$\alpha=\rho/a$ with $\rho>0$.
	The prescribed actions of $G$ therefore become
	$GV=\rho Y_0$.
	Set
	\[
	G_0=Y_0M^{-1}Y_0^H.
	\]
	Since $Y_0^HV=M$, we have $G_0V=Y_0$.
	Every Hermitian matrix $K$ satisfying $KV=0$
	has a unique representation
	\[
	K=ZHZ^H,\qquad H=H^H,
	\]
	because its range is contained in $\ker V^H$.
	Consequently, for each $\rho>0$, all Hermitian
	solutions of $GV=\rho Y_0$ are
	\[
	G=\rho G_0+ZHZ^H.
	\]
	
	To determine when this matrix is positive definite,
	let $T=[V\ Z]$, which is nonsingular. Then
	\[
	T^HGT=
	\begin{pmatrix}
		\rho M & \rho Y_0^HZ\\
		\rho Z^HY_0 &
		\rho Z^HY_0M^{-1}Y_0^HZ+H
	\end{pmatrix}.
	\]
	The upper-left block is positive definite,
	and the Schur complement of it is $H$.
	Hence $G>0$ if and only if $H>0$.
	When $n=2$, the lower block is absent, and
	positive definiteness follows directly from
	$\rho M>0$.
	
	Finally, $GV=\rho Y_0$ shows that
	\[
	Gx=\frac{\rho}{a}u,\qquad
	Gv=\frac{\rho}{\overline a}y,
	\]
	which imply $FG=GN_n$.
	Thus the displayed formula gives all Hermitian
	positive definite intertwining matrices,
	and the reduction criterion follows.
\end{proof}
\begin{corollary}\label{cor:rankone-target}
	Suppose that $\operatorname{rank}F=1$, $F^2=0$, and
	$b=x^HFy>0$.
	For every Hermitian positive definite solution $G$
	of $FG=GN_n$, the matrices
	\[
	U_+=G^{1/2},\qquad U_-=G^{-1/2}
	\]
	define a $3$-unitary reduction to complex form.
	Every complex target obtained by a $3$-unitary reduction of this pair
	is unitarily similar to
	$\lambda I_n+t\sqrt b\,N_n$.

	The cone of Hermitian positive definite solutions
	of $FG=GN_n$ has real dimension $1+(n-2)^2$.
	In particular, this cone is a single ray
	if and only if $n=2$.
\end{corollary}
\begin{proof}
	Let $G$ be a Hermitian positive definite solution
	of $FG=GN_n$, and choose $P$ such that $P^HP=G$.
	Then
	\[
	P^{-H}DP^H=PCP^{-1},
	\]
	so the corresponding transformation gives a common
	complex component.
	
	Let $F=uv^H$, and 
	$a=x^Hu,\ d=v^Hy$. The prescribed-action equations give
	\[
	Gx=\alpha u,\qquad
	Gv=\overline\alpha y,\qquad
	\alpha=\frac{\rho}{a},
	\]
	where $\rho=x^HGx>0$ and $ad=b$.
	Set	$p=Px,\ q=P^{-H}y$.
	Then
	\[
	PN_nP^{-1}=pq^H,\qquad q^Hp=y^Hx=0.
	\]
	Moreover,
	\[
	\|p\|^2=\rho,
	\qquad
	\|q\|^2
	=y^HG^{-1}y
	=\frac{\overline d}{\overline\alpha}
	=\frac{b}{\rho}.
	\]
	Thus $p$ and $q$ are orthogonal and
	$\|p\|\|q\|=\sqrt b$.
	Choose a unitary matrix $W$ such that
	\[
	W\frac{p}{\|p\|}=x,\qquad
	W\frac{q}{\|q\|}=y.
	\]
	It follows that
	\[
	W(PCP^{-1})W^H
	=\lambda I_n+t\sqrt b\,N_n.
	\]
	Taking $P=G^{1/2}$ gives the stated reducing
	transformation.
	
	For the dimension statement, fix the factorization
	of $F$ and the matrix $Z$ in
	\eqref{eq:rankone-all-positive}.
	The map $(\rho,H)\mapsto G$ defined above is injective
	and real-linear in $(\rho,H)$.
	$\rho$ is recovered as $x^HGx$, and then $H$
	is uniquely determined.
	The admissible parameter set consists of
	$\rho>0$ and the Hermitian positive definite
	matrices of order $n-2$, and therefore has real
	dimension $1+(n-2)^2$.
	
	When $n=2$, only the positive scalar parameter
	$\rho$ remains, so the solution cone is a single ray.
	When $n>2$, its dimension is greater than one,
	so it cannot be a single ray.
\end{proof}

The criteria also apply in arbitrary coordinates.
Let $C_0,D_0\in M_n(\mathbb C)$, with
\[
C_0=\lambda I_n+R_0,\qquad
\operatorname{rank}R_0=1,\qquad R_0^2=0.
\]
Write
\[
R_0=t\xi\zeta^H,\qquad t=\|R_0\|_2>0,
\]
where $\xi,\zeta\in\mathbb C^n$ are orthonormal.
Choose a unitary matrix $Q$ such that
$Q\xi=x$ and $Q\zeta=y$.
Then $QC_0Q^H=\lambda I_n+tN_n$.
The corresponding second component is
\[
D=
\begin{cases}
	\overline QD_0Q^T, & r=2,\\
	QD_0Q^H, & r=3.
\end{cases}
\]
The preceding criteria apply to
$F=(D-\lambda I_n)/t$ whenever
$\operatorname{rank}F=1$ and $F^2=0$.
If either condition fails, the corresponding
reduction is impossible.

For $3$-unitary reduction, the criterion can be
expressed directly in the original coordinates.
Set $S_0=D_0-\lambda I_n$.
Then the pair $(C_0,D_0)$ admits $3$-unitary
reduction to complex form if and only if
\[
\operatorname{rank}S_0=1,\qquad S_0^2=0,
\qquad
b:=\frac{\operatorname{tr}(R_0^HS_0)}
{\|R_0\|_2^2}\in(0,\infty).
\]
Indeed,
\begin{equation}\label{eq:rankone-invariant}
	x^HFy
	=\frac{\operatorname{tr}(R_0^HS_0)}
	{\|R_0\|_2^2}.
\end{equation}
This expression is unchanged under simultaneous
unitary similarity of $C_0$ and $D_0$.

The following example shows that the two-dimensional
criterion for $2$-unitary reduction does not extend
directly to higher dimensions.

\begin{example}
	Let $n\ge3$ and set $C=N_n=E_{12},\ D=F=E_{32}$.
	Let $G$ be the permutation matrix interchanging
	$e_1$ and $e_3$ and fixing the remaining standard
	basis vectors. Then $G$ is nonsingular and symmetric,
	and $FG=GN_n=E_{32}$. Thus the pair admits $2$-unitary reduction to
	complex form, although
	\[
	x^HFy=0,\qquad F\ne N_n^T.
	\]
	In contrast, $3$-unitary reduction is impossible,
	since the scalar positivity condition fails.
\end{example}

Table~\ref{tab:reduction-criteria} summarizes the explicit
criteria for the component classes considered above.
In its last two rows, $C=\lambda I_n+tN_n$ and
$D=\lambda I_n+tF$, where $t>0$,
$N_n=xy^T$, $x=e_1$, $y=e_2$,
$\operatorname{rank}F=1$, and $F^2=0$.
These assumptions are part of the criteria.

\begin{table}[htbp]
	\centering
	\caption{Summary of the rank-one square-zero reduction results}
	\label{tab:reduction-criteria}
	\small
	\renewcommand{\arraystretch}{1.25}
	\begin{tabular}{@{}p{0.23\linewidth}p{0.43\linewidth}p{0.25\linewidth}@{}}
		\toprule
		Component class & $2$-unitary reduction & $3$-unitary reduction\\
		\midrule
		Diagonal $C,D$
		& $m_{\alpha\beta}=m_{\beta\alpha}$ for every $\alpha\ne\beta$
		& $C=D$\\
		\addlinespace
		Order-two nilpotent parts
		& $F_{12}\ne0$ or $F=N_2^T$
		& $F_{12}\in(0,\infty)$\\
		\addlinespace
		Rank-one square-zero parts, $n\ge3$
		& $F=N_n^T$, or both\par
		$F(I_n-xx^T)\ne0$ and\par
		$(I_n-yy^T)F\ne0$
		& $x^HFy\in(0,\infty)$\\
		\bottomrule
	\end{tabular}
\end{table}

\section{Structure-preserving similarity and the algebra normalizer}
In this section, we study the complex transformations that
preserve the two labeled components of the represented
commutative quaternion algebra. We first characterize
structure-preserving unitary similarity and then determine
the unitary normalizer of the represented algebra. The latter
also reveals the additional symmetry that exchanges the two
idempotent components.
Set
\[
K=K_n=\begin{pmatrix}0&I_n\\I_n&0\end{pmatrix}.
\]
For $X\in M_{2n}(\mathbb C)$, define
\begin{equation}\label{eq:sharp-formulas}
	X^{\sharp_1}=X^H,\qquad
	X^{\sharp_2}=J_nX^TJ_n,\qquad
	X^{\sharp_3}=J_nX^HJ_n.
\end{equation}
By Proposition~\ref{prop:induced-adjoints},
these operations satisfy
\begin{equation}\label{eq:sharp-def}
	\etaop(A)^{\sharp_r}=\etaop(A^{\dagger_r}),
	\qquad
	A\in\Hc^{n\times n},\quad r=1,2,3.
\end{equation}
Thus their restrictions to $\mathcal E_{n,n}$
correspond to the three adjoint operations
on $\Hc^{n\times n}$.

\begin{proposition}\label{thm:structure-preserving}
	Let $A,B\in\Hc^{n\times n}$ and
	$r\in\{1,2,3\}$.
	The following statements are equivalent.
	\begin{enumerate}[label=(\roman*),leftmargin=2em]
		\item
		$A$ and $B$ are $r$-unitarily similar.
		
		\item
		There exists $V\in M_{2n}(\mathbb C)$ such that
		\begin{align}
			VK&=KV,\label{eq:V-structure}\\
			VV^{\sharp_r}&=V^{\sharp_r}V=I_{2n},
			\label{eq:V-unitary}\\
			\etaop(B)&=V\etaop(A)V^{\sharp_r}.
			\label{eq:V-similarity}
		\end{align}
	\end{enumerate}
	For each matrix $V$ satisfying \textup{(ii)},
	there is a unique $r$-unitary matrix
	$U\in\Hc^{n\times n}$ such that
	\[
	V=\etaop(U),\qquad B=UAU^{\dagger_r}.
	\]
\end{proposition}

\begin{proof}
	Suppose that $B=UAU^{\dagger_r}$ for an $r$-unitary
	matrix $U$, and set $V=\etaop(U)$.
	Since $V\in\mathcal E_{n,n}$, we have $VK=KV$.
	The multiplicativity of $\etaop$ and its compatibility
	with the adjoint operations yield
	\[
	VV^{\sharp_r}
	=\etaop(UU^{\dagger_r})=I_{2n},
	\qquad
	V^{\sharp_r}V
	=\etaop(U^{\dagger_r}U)=I_{2n},
	\]
	and
	\[
	\etaop(B)=V\etaop(A)V^{\sharp_r}.
	\]
	Thus \textup{(ii)} holds.
	
	Conversely, suppose that $V$ satisfies \textup{(ii)}.
	The relation $VK=KV$ implies that
	\[
	V=\begin{pmatrix}V_1&V_2\\V_2&V_1\end{pmatrix}
	=\etaop(U),
	\qquad U=V_1+\ju V_2.
	\]
	Using the compatibility of $\etaop$ with the adjoint
	operations, the two identities in
	\eqref{eq:V-unitary} become
	\[
	\etaop(UU^{\dagger_r})=I_{2n},
	\qquad
	\etaop(U^{\dagger_r}U)=I_{2n}.
	\]
	By injectivity of $\etaop$, $U$ is $r$-unitary.
	Similarly, \eqref{eq:V-similarity} shows
	\[
	\etaop(B)=\etaop(UAU^{\dagger_r}),
	\]
	and hence $B=UAU^{\dagger_r}$.
	The matrix $U$ corresponding to $V$ is unique,
	again by injectivity of $\etaop$.
\end{proof}
The commutation condition $VK=KV$ in
Proposition~\ref{thm:structure-preserving}
ensures that conjugation by $V$ fixes the two
central idempotents corresponding to $e_+$ and $e_-$,
and hence preserves each associated component
subalgebra.
This condition is stronger than requiring a matrix to
normalize $\mathcal E_{n,n}$, since such a matrix may
interchange the two idempotent components.
Such an exchange cannot be realized by an inner
automorphism of $M_n(\Hc)$, since inner
automorphisms fix every central element.

\begin{definition}
	The unitary normalizer of $\mathcal E_{n,n}$ is
	\[
	\mathcal N_n
	=\{V\in\mathrm U(2n):
	V\mathcal E_{n,n}V^H=\mathcal E_{n,n}\}.
	\]
	Let
	\[
	\Pi_\pm=\etaop(e_\pm I_n)
	=\frac12(I_{2n}\pm K).
	\]
	An element $V\in\mathcal N_n$ is called
	component-preserving if
	\[
	V\Pi_\pm V^H=\Pi_\pm,
	\]
	and component-swapping if
	\[
	V\Pi_\pm V^H=\Pi_\mp.
	\]
\end{definition}

The following result describes the unitary normalizer
of $\mathcal E_{n,n}$ and distinguishes transformations
that preserve the two components from those that
interchange them.
\begin{proposition}\label{thm:normalizer}
	Let $V\in\mathrm U(2n)$ and set
	$\widetilde V=W^HVW$.
	Then $V\in\mathcal N_n$ if and only if
	$\widetilde V$ has one of the following forms
	\[
	\widetilde V=
	\begin{pmatrix}
		U_+&0\\
		0&U_-
	\end{pmatrix}
	\quad\text{or}\quad
	\widetilde V=
	\begin{pmatrix}
		0&U_+\\
		U_-&0
	\end{pmatrix},
	\qquad U_+,U_-\in\mathrm U(n).
	\]
	The first form is component-preserving,
	and the second is component-swapping.
	Moreover,
	\[
	\mathcal N_n\cong
	\bigl(\mathrm U(n)\times\mathrm U(n)\bigr)
	\rtimes\mathbb Z_2,
	\]
	where $\mathbb Z_2$ is the cyclic group of order two,
	whose nontrivial element acts by interchanging the two factors.
\end{proposition}

\begin{proof}
	Since
	\[
	W^H\mathcal E_{n,n}W
	=\mathcal A
	:=\{\operatorname{diag}(X,Y):
	X,Y\in M_n(\mathbb C)\},
	\]
	the condition $V\in\mathcal N_n$ is equivalent to
	\[
	\widetilde V\mathcal A\widetilde V^H=\mathcal A.
	\]
	The two minimal central idempotents of $\mathcal A$
	are
	\[
	E_+=\operatorname{diag}(I_n,0),
	\qquad
	E_-=\operatorname{diag}(0,I_n).
	\]
	Conjugation by $\widetilde V$ is an automorphism
	of $\mathcal A$, so it permutes $E_+$ and $E_-$.
	
	If both idempotents are fixed, $\widetilde V$
	preserves their ranges and is therefore block
	diagonal. If they are interchanged,
	$\widetilde V$ maps each range onto the other
	and is therefore block anti-diagonal.
	In either case, unitarity implies that the two
	nonzero blocks belong to $\mathrm U(n)$.
	Conversely, each displayed block form is unitary
	and normalizes $\mathcal A$.
	This proves the characterization and the assertions
	about component preservation and exchange.
	
	The block-diagonal matrices form a normal subgroup
	isomorphic to $\mathrm U(n)\times\mathrm U(n)$.
	The matrix
	\[
	S=\begin{pmatrix}0&I_n\\I_n&0\end{pmatrix}
	\]
	has order two, and every block anti-diagonal element
	is the product of a block-diagonal element and $S$.
	Moreover,
	\[
	S\operatorname{diag}(U_+,U_-)S^{-1}
	=\operatorname{diag}(U_-,U_+).
	\]
	Hence the normalizer is the stated semidirect product.
\end{proof}

Consequently, for $A,B\in\Hc^{n\times n}$,
the complex representations $\etaop(A)$ and $\etaop(B)$
are unitarily similar by an element of $\mathcal N_n$
if and only if either
\[
B_+=U_+A_+U_+^H,\qquad
B_-=U_-A_-U_-^H,
\]
or
\[
B_+=U_+A_-U_+^H,\qquad
B_-=U_-A_+U_-^H
\]
for some $U_+,U_-\in\mathrm U(n)$.
The second alternative corresponds to exchanging
the two idempotent components.
Since $W$ is unitary and
\[
W^H\etaop(A)W=\operatorname{diag}(A_+,A_-),
\]
the matrices $\etaop(A)$ and $\etaop(B)$ are
unitarily similar over $\mathbb C$ if and only if
$\operatorname{diag}(A_+,A_-)$ and
$\operatorname{diag}(B_+,B_-)$ are unitarily similar.
Without a structural restriction on the conjugating
matrix, however, this condition does not imply
$r$-unitary similarity of $A$ and $B$ for any
$r\in\{1,2,3\}$.
For $r=2,3$, the reverse implication also fails
in general.
The following examples establish both failures.

\begin{example}\label{ex:scalar-obstruction}
	Let $A=\ju$ and $B=-\ju$. Then
	\[
	\etaop(A)=\begin{pmatrix}0&1\\1&0\end{pmatrix},
	\qquad
	\etaop(B)=\begin{pmatrix}0&-1\\-1&0\end{pmatrix}.
	\]
	The unitary matrix $V=\operatorname{diag}(1,-1)$
	satisfies
	\[
	V\etaop(A)V^H=\etaop(B).
	\]
	However, for every $r$-unitary scalar $u\in\Hc$,
	commutativity shows
	\[
	uAu^{\dagger_r}
	=\ju\,uu^{\dagger_r}=\ju\ne B.
	\]
	Thus $A$ and $B$ are not $r$-unitarily similar
	for any $r\in\{1,2,3\}$.
	Here $VK\ne KV$, so $V$ does not belong to
	the image of $\etaop$.
\end{example}

For $r=2,3$, ordinary unitary similarity of the
complex representations is not necessary either.

\begin{example}\label{ex:nonunitary-forward}
	Set
	\[
	P=\begin{pmatrix}1&1\\0&1\end{pmatrix},
	\qquad
	C=\begin{pmatrix}1&0\\0&2\end{pmatrix},
	\qquad
	T=PCP^{-1}
	=\begin{pmatrix}1&1\\0&2\end{pmatrix}.
	\]
	Define $A,B\in\Hc^{2\times2}$ by
	\[
	A_+=C,\qquad A_-=0,\qquad
	B_+=T,\qquad B_-=0.
	\]
	For $r=2$, take $U_+=P$ and $U_-=P^{-T}$.
	For $r=3$, take $U_+=P$ and $U_-=P^{-H}$.
	These components define an $r$-unitary matrix $U$
	satisfying
	\[
	B=UAU^{\dagger_r}.
	\]
	Thus $A$ and $B$ are both $2$-unitarily and
	$3$-unitarily similar.
	
	On the other hand,
	\[
	W^H\etaop(A)W=\operatorname{diag}(C,0),
	\qquad
	W^H\etaop(B)W=\operatorname{diag}(T,0).
	\]
	The first matrix is normal, whereas the second
	is not, since $T$ is not normal.
	As normality is preserved under unitary similarity,
	$\etaop(A)$ and $\etaop(B)$ are not unitarily
	similar over $\mathbb C$.
\end{example}

\section{Simultaneous diagonalization and joint spectral data}
In this section, we study simultaneous diagonalization of
finite families of commutative quaternion matrices. We describe
the problem componentwise, identify the resulting joint spectral
data, and record the associated stabilizer groups.

The component characterization extends to simultaneous
diagonalization of finite matrix families.
A matrix over $\Hc$ is diagonal if and only if
both of its complex components are diagonal.
The criteria below follow from the corresponding
classical simultaneous diagonalization results over
$\mathbb C$, see~\cite{HornJohnson2013}.

\begin{proposition}
	Let $A_1,\ldots,A_m\in\Hc^{n\times n}$ and
	$r\in\{1,2,3\}$.
	There exists a single $r$-unitary matrix $U$ such that
	\[
	UA_sU^{\dagger_r}
	\quad\text{is diagonal for every }s=1,\ldots,m
	\]
	if and only if the corresponding condition below holds.
	\begin{enumerate}[label=(\roman*),leftmargin=2em]
		\item
		For $r=1$, each of the two families
		\[
		\{A_{s,+}:1\le s\le m\},
		\qquad
		\{A_{s,-}:1\le s\le m\}
		\]
		consists of pairwise commuting normal matrices.
		
		\item
		For $r=2$, the matrices in
		\[
		\{A_{s,+},A_{s,-}^T:1\le s\le m\}
		\]
		commute pairwise and are individually
		diagonalizable over $\mathbb C$.
		
		\item
		For $r=3$, the matrices in
		\[
		\{A_{s,+},A_{s,-}^H:1\le s\le m\}
		\]
		commute pairwise and are individually
		diagonalizable over $\mathbb C$.
	\end{enumerate}
\end{proposition}

\begin{proof}
	For $r=1$, the component formulas yield
	\[
	B_{s,+}=U_+A_{s,+}U_+^H,\qquad
	B_{s,-}=U_-A_{s,-}U_-^H,
	\]
	where $U_+,U_-\in\mathrm U(n)$ may be chosen
	independently. Thus simultaneous diagonalization
	is equivalent to simultaneous unitary diagonalization
	of each component family.
	
	A finite family of complex matrices is simultaneously
	unitarily diagonalizable if and only if its members
	are normal and commute pairwise.
	For sufficiency, choose a nonscalar member and
	decompose the space into its eigenspaces.
	Its spectral projections are polynomials in that
	matrix, so they commute with every member of the
	family. Hence these eigenspaces reduce every member.
	The restrictions remain normal and commute pairwise,
	and induction on the dimension yields the result.
	If all members are scalar, the assertion is immediate.
	Necessity follows from the corresponding properties
	of diagonal matrices. This proves \textup{(i)}.
	
	For $r=2$, write $U_+=P$ and $U_-=P^{-T}$,
	where $P\in\mathrm{GL}_n(\mathbb C)$.
	The component formulas yield
	\[
	B_{s,+}=PA_{s,+}P^{-1},\qquad
	B_{s,-}^T=PA_{s,-}^TP^{-1}.
	\]
	Since a matrix is diagonal if and only if its
	transpose is diagonal, the required reduction is
	equivalent to simultaneous diagonalization by
	similarity of the combined family
	\[
	\{A_{s,+},A_{s,-}^T:1\le s\le m\}.
	\]
	A finite family of complex matrices is simultaneously
	diagonalizable if and only if its members commute
	pairwise and are individually diagonalizable.
	Indeed, the eigenspaces of any member are invariant
	under all the others. The restrictions remain
	diagonalizable, since their minimal polynomials
	divide the original square-free minimal polynomials.
	Successive decomposition into eigenspaces therefore
	gives a common eigenbasis. The converse follows
	immediately from simultaneous diagonalization.
	This proves \textup{(ii)}.
	
	For $r=3$, write $U_+=P$ and $U_-=P^{-H}$.
	Then
	\[
	B_{s,+}=PA_{s,+}P^{-1},\qquad
	B_{s,-}^H=PA_{s,-}^HP^{-1}.
	\]
	A matrix is diagonal if and only if its conjugate
	transpose is diagonal. Applying the same argument
	to the combined family
	\[
	\{A_{s,+},A_{s,-}^H:1\le s\le m\}
	\]
	proves \textup{(iii)}.
\end{proof}

For a simultaneously diagonalizable family
$X_1,\ldots,X_\ell\in M_n(\mathbb C)$, a tuple
$\lambda=(\lambda_1,\ldots,\lambda_\ell)\in\mathbb C^\ell$
is a joint eigenvalue tuple if the joint eigenspace
\[
E_\lambda=\bigcap_{s=1}^{\ell}
\ker(X_s-\lambda_s I_n)
\]
is nonzero. Its multiplicity is $\dim_{\mathbb C}E_\lambda$.

\begin{corollary}
	Let $A_1,\ldots,A_m$ and $B_1,\ldots,B_m$
	be two families in $\Hc^{n\times n}$, each
	simultaneously $r$-unitarily diagonalizable.
	The two families are simultaneously $r$-unitarily
	similar if and only if the corresponding condition
	below holds:
	\begin{enumerate}[label=(\roman*),leftmargin=2em]
		\item
		For $r=1$, the families
		$(A_{1,+},\ldots,A_{m,+})$ and
		$(B_{1,+},\ldots,B_{m,+})$
		have the same multiset of joint eigenvalue tuples,
		and the same holds separately for the minus
		component families.
		
		\item
		For $r=2$, the combined families
		\[
		(A_{1,+},\ldots,A_{m,+},
		A_{1,-}^T,\ldots,A_{m,-}^T)
		\]
		and
		\[
		(B_{1,+},\ldots,B_{m,+},
		B_{1,-}^T,\ldots,B_{m,-}^T)
		\]
		have the same multiset of joint eigenvalue tuples.
		
		\item
		For $r=3$, the condition in \textup{(ii)} holds
		with each transpose replaced by a conjugate
		transpose.
	\end{enumerate}
	Each joint eigenvalue tuple is counted with
	multiplicity equal to the dimension of its
	joint eigenspace.
\end{corollary}

\begin{proof}
	For $r=1$, simultaneous $r$-unitary similarity
	is equivalent to independent simultaneous unitary
	similarity of the two component families.
	In simultaneous diagonal coordinates, each family
	is determined, up to a common coordinate permutation,
	by its joint eigenvalue tuples and their
	multiplicities. Thus the plus and minus component
	families may be matched independently.
	
	For $r=2$, simultaneous $r$-unitary similarity
	is equivalent to simultaneous similarity of the
	combined families formed by the plus components
	and the transposes of the minus components.
	A common similarity preserves their joint
	eigenspaces and dimensions. Conversely, equality
	of the joint eigenvalue multisets gives a single
	coordinate permutation matching the two combined
	families in simultaneous diagonal coordinates.
	This yields the required common similarity.
	
	The argument for $r=3$ is identical, with conjugate
	transposes in place of transposes.
\end{proof}

The following example shows that the separate
component spectra do not determine the coupled
similarity class.

\begin{example}
	Define $A,B\in\Hc^{2\times2}$ by
	\[
	A_+=B_+=\operatorname{diag}(1,2),\qquad
	A_-=\operatorname{diag}(3,4),\qquad
	B_-=\operatorname{diag}(4,3).
	\]
	The plus components coincide, and the minus
	components are unitarily similar by a coordinate
	permutation. Hence $A$ and $B$ are $1$-unitarily
	similar.
	
	For both $r=2$ and $r=3$, the joint eigenvalue
	multisets of the corresponding combined component
	families are
	\[
	\{(1,3),(2,4)\}
	\quad\text{and}\quad
	\{(1,4),(2,3)\},
	\]
	respectively. These multisets differ, so $A$ and $B$
	are neither $2$-unitarily nor $3$-unitarily similar.
\end{example}

For a simultaneously $r$-unitarily diagonalizable
family $A_1,\ldots,A_m$, define
\[
\operatorname{Stab}_r(A_1,\ldots,A_m)
=
\left\{
U\in\Hc^{n\times n}:
U\text{ is }r\text{-unitary},\
UA_sU^{\dagger_r}=A_s
\text{ for all }s
\right\}.
\]
For $r=1$, denote by $d_a^+$ and $d_b^-$
the joint eigenspace dimensions of the plus
and minus component families, respectively.
For $r=2,3$, denote by $d_a^{(r)}$ the joint
eigenspace dimensions of
\[
\begin{cases}
	(A_{1,+},\ldots,A_{m,+},
	A_{1,-}^T,\ldots,A_{m,-}^T), & r=2,\\
	(A_{1,+},\ldots,A_{m,+},
	A_{1,-}^H,\ldots,A_{m,-}^H), & r=3.
\end{cases}
\]
In each case, the dimensions are indexed by
the distinct joint eigenvalue tuples.

\begin{proposition}
	With the notation above,
	\[
	\operatorname{Stab}_1(A_1,\ldots,A_m)
	\cong
	\prod_a\mathrm U(d_a^+)
	\times
	\prod_b\mathrm U(d_b^-),
	\]
	whereas
	\[
	\operatorname{Stab}_r(A_1,\ldots,A_m)
	\cong
	\prod_a\mathrm{GL}_{d_a^{(r)}}(\mathbb C),
	\qquad r=2,3.
	\]
\end{proposition}
\begin{proof}
	A simultaneous diagonalizing transformation conjugates
	the stabilizer to an isomorphic group.
	
	For $r=1$, the plus and minus components of an
	$r$-unitary matrix are independent unitary matrices.
	Each must commute with every member of its
	corresponding component family. Such a matrix
	preserves every joint eigenspace, since
	\[
	A_{s,\pm}v=\lambda_s v
	\quad\Longrightarrow\quad
	A_{s,\pm}U_\pm v=\lambda_s U_\pm v.
	\]
	Conversely, an arbitrary unitary transformation
	on each joint eigenspace commutes with the entire
	component family, because every member acts as
	a scalar on that space. The two components
	therefore give the stated product of unitary groups.
	
	For $r=2$, write $U_+=P$ and $U_-=P^{-T}$.
	The stabilizer conditions are equivalent to
	\[
	PA_{s,+}=A_{s,+}P,\qquad
	PA_{s,-}^T=A_{s,-}^TP
	\quad\text{for every }s.
	\]
	Thus $P$ preserves each joint eigenspace of the
	combined family. Conversely, any invertible
	transformation on each such space commutes with
	the combined family. These transformations form
	\[
	\prod_a\mathrm{GL}_{d_a^{(2)}}(\mathbb C),
	\]
	and each determines a unique $2$-unitary matrix
	through $U_+=P$ and $U_-=P^{-T}$.
	
	For $r=3$, the same argument applies with
	$U_-=P^{-H}$ and $A_{s,-}^H$ in place of
	$A_{s,-}^T$, giving the remaining isomorphism.
\end{proof}

%\appendix

\section{Condition-number constraints and simultaneous norm reduction}
\label{app:condition-number}
We record a quantitative application of the coupled
similarities, concerning simultaneous norm reduction
under a condition-number constraint.

Diagonal scaling and its generalized-eigenvalue
formulations are discussed in Boyd et al.
\cite[Sections 3.1--3.4]{BoydEtAl1994}.
Max-algebraic methods for diagonal similarity scaling
and their path interpretation are developed by
Butkovi\v{c} and Schneider~\cite{ButkovicSchneider2005}.
Here we consider a family of individual matrix units
indexed by a directed acyclic graph. A longest-path
product gives a lower bound for every invertible
conjugating matrix, and a positive diagonal matrix
attains that bound. Throughout the appendix,
$\|\cdot\|_2$ is the spectral norm and
$\kappa_2(P)=\|P\|_2\|P^{-1}\|_2$ is the spectral
condition number.

\begin{theorem}
	Let $\mathcal G$ be a finite directed acyclic graph on $\{1,\ldots,n\}$
	with a nonempty edge set $\mathcal A$. Let $L\ge1$ be the largest
	number of edges in a directed path. For every $K\ge1$,
	\[
	\min_{\substack{P\in\GL_n(\mathbb C)\\\kappa_2(P)\le K}}
	\max_{(i,j)\in\mathcal A}\|PE_{ij}P^{-1}\|_2=K^{-1/L}.
	\]
	Here $E_{ij}$ denotes the matrix unit with its only nonzero entry
	equal to one in position $(i,j)$. A positive diagonal matrix attains
	the minimum, even though the optimization permits arbitrary invertible
	complex matrices.
\end{theorem}
\begin{proof}
	Choose a directed path $i_0\to i_1\to\cdots\to i_L$ of length $L$.
	Its matrix-unit product equals $E_{i_0i_L}$. For any admissible $P$,
	submultiplicativity gives
	\[
	\left(\max_{(i,j)\in\mathcal A}\|PE_{ij}P^{-1}\|_2\right)^L
	\ge\|PE_{i_0i_L}P^{-1}\|_2
	\ge\frac{\|E_{i_0i_L}\|_2}{\kappa_2(P)}\ge K^{-1}.
	\]
	For each vertex $j$, let $h(j)$ be the length of a longest directed
	path ending at $j$. Acyclicity implies that these lengths are finite,
	with $\min_jh(j)=0$ and $\max_jh(j)=L$. Each edge $i\to j$
	satisfies $h(j)\ge h(i)+1$. Set
	\[
	P_K=\diag(K^{h(1)/L},\ldots,K^{h(n)/L}).
	\]
	Then $\kappa_2(P_K)=K$ and
	\[
	P_KE_{ij}P_K^{-1}=K^{(h(i)-h(j))/L}E_{ij},
	\]
	whose norm is at most $K^{-1/L}$ on every edge.
	This attains the lower bound.
\end{proof}

\begin{remark}
	For a positive diagonal conjugator $P=\diag(e^{x_1},\ldots,e^{x_n})$, the logarithm of the maximum transformed matrix-unit norm is $\max_{(i,j)\in\mathcal A}(x_i-x_j)$, while $\log\kappa_2(P)=\max_i x_i-\min_i x_i$. Thus the diagonal subproblem is the elementary difference-constraint problem of maximizing $t$ subject to
	\[
	x_j-x_i\ge t,\ (i,j)\in\mathcal A,\qquad
	\max_i x_i-\min_i x_i\le\log K.
	\]
	The longest-path sum gives $Lt\le\log K$, and the heights used in the proof attain equality. The matrix-product lower bound in the theorem is stronger than this diagonal calculation. It applies to every invertible complex $P$ and proves that a nondiagonal conjugator cannot improve the value. The same bound determines the smallest condition number
	required to reduce all transformed matrix-unit norms
	to at most a prescribed tolerance.
\end{remark}

\begin{corollary}
	For the graph and matrix-unit family above and $0<\varepsilon\le1$,
	\[
	\min\left\{\kappa_2(P):P\in\GL_n(\mathbb C),\;
	\max_{(i,j)\in\mathcal A}\|PE_{ij}P^{-1}\|_2\le\varepsilon\right\}
	=\varepsilon^{-L}.
	\]
\end{corollary}
\begin{proof}
	The longest-path product gives the lower bound
	$\kappa_2(P)\ge\varepsilon^{-L}$. The matrix $P_K$ in the
	preceding proof attains it for $K=\varepsilon^{-L}$.
\end{proof}

To relate this estimate to the coupled similarities, prescribe
$A_{(i,j),+}=E_{ij}$ and $A_{(i,j),-}=0$ on each edge.
For $r=2$ choose $U_+=P$, $U_-=P^{-T}$. For $r=3$ choose
$U_+=P$, $U_-=P^{-H}$. The transformed minus components remain zero,
and the transformed plus components are $PE_{ij}P^{-1}$.
Writing $B_{(i,j)}=UA_{(i,j)}U^{\dagger_r}$, define the residual
relative to the zero family by
\[
\mathcal R(U)=\max_{(i,j)\in\mathcal A}
\max\{\|B_{(i,j),+}\|_2,\|B_{(i,j),-}\|_2\}.
\]
Thus the theorem yields $\min\mathcal R(U)=K^{-1/L}$ under
the constraint $\kappa_2(U_+)\le K$ for $r=2,3$.
This constraint refers to the plus
component, not to the condition number of the full complex representation.
No invertible transformation sends the family exactly to zero, although
the minimum residual tends to zero as $K\to\infty$.
For the first conjugation, the corresponding residual remains one,
since unitary similarity preserves the spectral norm.

\begin{example}
	For the path $1\to2\to3\to4$, the optimal residual is $K^{-1/3}$,
	attained by $\diag(1,K^{1/3},K^{2/3},K)$.
	For the graph with edges $1\to2$, $1\to3$, $2\to4$, and $3\to4$,
	it is $K^{-1/2}$, attained by $\diag(1,K^{1/2},K^{1/2},K)$.
	This example illustrates how the length of a longest
	directed path determines the optimal exponent.
\end{example}

\section*{Declarations}

\noindent \textbf{Ethics approval}

\noindent Not applicable.

\noindent \textbf{Competing interests}

\noindent The authors declare that there is no conflict of interest or competing interest.

\noindent \textbf{Authors' contributions}

\noindent All authors contributed equally to this work.

\noindent \textbf{Funding}

\noindent No Funding.

\noindent \textbf{Availability of data and materials}

\noindent Data sharing is not applicable to this article as no data sets were generated or analyzed during the current study.

\end{document}